\documentclass[11pt,a4paper]{article}
\usepackage[T1]{fontenc}
\usepackage[utf8]{inputenc}
\usepackage{lmodern}
\usepackage[margin=26mm]{geometry}
\usepackage{amsmath,amssymb,amsthm,mathtools,enumerate}
\usepackage[unicode,hidelinks]{hyperref}
\newenvironment{keywords}{\par\smallskip\noindent\small\textbf{Keywords}\quad\ignorespaces}{\par}
\newenvironment{amscode}{\par\smallskip\noindent\small\textbf{AMS classification}\quad\ignorespaces}{\par}
\allowdisplaybreaks
\theoremstyle{plain}
\newtheorem{theorem}{Theorem}[section]
\newtheorem{lemma}[theorem]{Lemma}

\newtheorem{conj}{Conjecture}
\newcommand{\Sym}{\operatorname{Sym}}
\newcommand{\Aut}{\operatorname{Aut}}
\newcommand{\Cay}{\operatorname{Cay}}
\newcommand{\Stab}{\operatorname{Stab}}
\newcommand{\fix}{\operatorname{fix}}

\newcommand{\F}{\mathbb F}

\newcommand{\Z}{\mathbb Z}

\newcommand{\ord}{\operatorname{ord}}
\newcommand{\calB}{\mathcal B}
\newcommand{\calC}{\mathcal C}
\newcommand{\calD}{\mathcal D}
\newcommand{\calE}{\mathcal E}

\hypersetup{pdftitle={A sufficient condition for the direct product of two DCI-groups to remain a DCI-group},pdfauthor={Tingzeng Wu, Liang Qin, Xing Gao}}
\title{A sufficient condition for the direct product\\ of two DCI-groups to remain a DCI-group}
\author{Tingzeng Wu\textsuperscript{a,b}\thanks{Corresponding author: Tingzeng Wu, \href{mailto:mathtzwu@163.com}{mathtzwu@163.com}.}, Liang Qin\textsuperscript{a} and Xing Gao\textsuperscript{c}\\[0.7em]
  \begin{minipage}{0.97\textwidth}
  \centering\footnotesize
  \textsuperscript{a}School of Mathematics and Statistics, Qinghai Minzu University, Xining, Qinghai 810007, P.R.~China\\[0.28em]
  \textsuperscript{b}Qinghai Institute of Applied Mathematics, Xining, Qinghai 810007, P.R.~China\\[0.28em]
  \textsuperscript{c}School of Mathematics and Statistics, Lanzhou University, Lanzhou, Gansu 730000, P.R.~China\\[0.6em]
  Liang Qin: \href{mailto:ql22120806@126.com}{ql22120806@126.com}\qquad Xing Gao: \href{mailto:gaoxing@lzu.edu.cn}{gaoxing@lzu.edu.cn}
  \end{minipage}}
\date{}

\begin{document}
\maketitle
\begin{abstract}
While studying when the direct product of two finite DCI-groups is again a DCI-group, Kov\'acs and Muzychuk conjectured that if $G$ and $H$ are finite DCI-groups with $\gcd(|G|,|H|)=1$, then $G\times H$ is a DCI-group. We study this problem and find a counterexample showing that the conjecture does not hold. Furthermore, we give a theorem stating that if $G$ and $H$ are finite DCI-groups, $\gcd(|G|,|H|)=1$, and $\Omega(|G|)+\Omega(|H|)\le3$, then $G\times H$ is a DCI-group, where $\Omega(n)$ is the total number of prime factors of $n$, counted with multiplicity. In addition, we prove that $3$ is the optimal upper bound on the sum $\Omega(|G|)+\Omega(|H|)$. 
\end{abstract}
\begin{amscode}
20B25, 05C25, 05C60, 05C20
\end{amscode}

\section{Introduction}\label{sec:intro}

Let $G$ be a finite group. Given $S\subseteq G\setminus\{1\}$, where $1$ is the identity element of $G$, let $\Cay(G,S)$ denote the Cayley digraph with vertex set $G$ and arc set $\{(g,gs):g\in G,\ s\in S\}$. There is an arc from $g$ to $h$ exactly when $g^{-1}h\in S$. The set $S$ is called the connection set of $\Cay(G,S)$. Since $1\notin S$, the digraph has no loops. If $\alpha\in\Aut(G)$ satisfies $\alpha(S)=T$, then $\alpha$ induces an isomorphism from $\Cay(G,S)$ to $\Cay(G,T)$. The group $G$ is called a \emph{DCI-group} (directed Cayley isomorphism group) if, for all connection sets $S,T$, $\Cay(G,S)\cong\Cay(G,T)$ implies that there exists $\alpha\in\Aut(G)$ with $\alpha(S)=T$. The direct product $G\times H$ of two finite groups $G$ and $H$ is the group on the set $\{(g,h):g\in G,\ h\in H\}$ with multiplication defined by $(g,h)(g',h')=(gg',hh')$ and identity $(1,1)$. 

\looseness=-1
Let $C_n=\Z/n\Z$ denote the cyclic group of order~$n$. Its automorphisms are precisely the maps $u\mapsto ku$ with $\gcd(k,n)=1$, and we call them multipliers modulo~$n$. Let $S,T\subseteq C_n$. If a multiplier $\sigma$ satisfies $\sigma(S)=T$, then $\sigma$ gives an isomorphism from $\Cay(C_n,S)$ to $\Cay(C_n,T)$. In 1967, \'Ad\'am~\cite{Adam1967} posed the multiplier problem: must $\Cay(C_n,S)\cong\Cay(C_n,T)$ imply $\sigma(S)=T$ for some multiplier $\sigma$? In 1977, Babai~\cite{Babai} proved that $G$ is a DCI-group if and only if, for every connection set $S$, any two regular subgroups of $\Aut(\Cay(G,S))$ isomorphic to $G$ are conjugate in $\Aut(\Cay(G,S))$, where a regular subgroup is one that acts transitively on the vertex set with no nonidentity element fixing a point. Muzychuk~\cite{muzychuk1995,Muzychuk} proved that cyclic groups of square-free order are DCI-groups and completed the classification of cyclic DCI-groups: cyclic groups of odd prime order are DCI-groups, whereas the cyclic group of order $p^2$ is not a DCI-group for any odd prime $p$. Muzychuk~\cite{muzychuk2004} later solved the isomorphism problem for colored Cayley graphs on cyclic groups of arbitrary order. For $G$ and $H$ of coprime orders, Bidwell et al.~\cite{BCM} proved that $\Aut(G\times H)=\Aut(G)\times\Aut(H)$. Kov\'acs and Muzychuk~\cite{KM} proved that $C_p^2\times C_q$ is a DCI-group whenever $p,q$ are distinct primes. Dobson~\cite{dobson2018} subsequently established a Sylow reduction for the isomorphism problem on abelian groups whose Sylow subgroups are elementary abelian or cyclic, where elementary abelian means that every nonidentity element has prime order. Moreover, Yang et al.~\cite{feng2026} studied several group-theoretic conditions for the isomorphism problem of normal and nonnormal Cayley graphs on generalized quaternion groups. These properties concern the isomorphism of normal Cayley graphs or digraphs (that is, Cayley graphs or digraphs whose left regular representation is normal in the automorphism group) and the position of regular subgroups in their automorphism groups. They are related to Babai's criterion used below, but the DCI property studied here places no normality requirement on the Cayley digraphs, so the two settings have different emphases. See~\cite{dobsonmorris2026,li2001,liu2022,wu2026,xie2025b} for more on the isomorphism problem for Cayley graphs.

The result of Bidwell et al.~\cite{BCM} shows that, when $G$ and $H$ have coprime orders, every automorphism of $G\times H$ has the form $\alpha\times\beta$ with $\alpha\in\Aut(G)$ and $\beta\in\Aut(H)$. In subsequent work, Kov\'acs and Muzychuk~\cite{KM} therefore formulated Conjecture~\ref{conj:coprime}.

\begin{conj}\label{conj:coprime}
(\cite{KM})
If $G$ and $H$ are finite DCI-groups and $\gcd(|G|,|H|)=1$, then $G\times H$ is a DCI-group.
\end{conj}

P\'alfy~\cite{Palfy} observed that resolving Conjecture~\ref{conj:coprime} would reduce the classification of finite DCI-groups to groups that cannot be decomposed into two nontrivial direct factors of coprime orders.
But Conjecture~\ref{conj:coprime} does not hold in general. Take $G=A_4$ and $H=C_5$, which have coprime orders and are both DCI-groups. There are two isomorphic Cayley digraphs on $A_4\times C_5$ whose six-element connection sets lie in distinct $\Aut(A_4\times C_5)$-orbits, so $A_4\times C_5$ is not a DCI-group.
We therefore ask which additional conditions make Conjecture~\ref{conj:coprime} hold.

In this paper we study when the direct product of two DCI-groups is again a DCI-group and give a sufficient condition. We first introduce some notation. Let $A_4$ denote the alternating group of degree four. Two finite groups $G$ and $H$ have coprime orders if $\gcd(|G|,|H|)=1$. For a positive integer $n=\prod_{i=1}^{k}p_i^{a_i}$ with distinct $p_i$, let $\Omega(n)=\sum_{i=1}^{k}a_i$ denote the total number of prime factors of $n$, counted with multiplicity, and put $\Omega(1)=0$. Write $|G|=m=\prod_{i=1}^{k}p_i^{a_i}$ and $|H|=n=\prod_{i=1}^{k}p_i^{b_i}$ with $a_i,b_i\ge0$, where $p_1,\dots,p_k$ are the prime divisors of $mn$. Then $\Omega(mn)=\Omega(m)+\Omega(n)$, and since $|G\times H|=mn$, we have $\Omega(|G\times H|)=\Omega(|G|)+\Omega(|H|)$. The sufficient condition we obtain is as follows.

\begin{theorem}\label{th:main}
If $G$ and $H$ are finite DCI-groups, $\gcd(|G|,|H|)=1$, and $\Omega(|G|)+\Omega(|H|)\le3$, then $G\times H$ is a DCI-group.
\end{theorem}

Theorem~\ref{th:main} adds the condition $\Omega(|G|)+\Omega(|H|)\le3$ to Conjecture~\ref{conj:coprime}. It is then natural to ask whether the upper bound $3$ in this condition is optimal. Our further study shows that $3$ is the optimal upper bound. We obtain the following theorem.

\begin{theorem}\label{th:sharp}
Let $k$ be a nonnegative integer. If $0\le k\le3$, then, for any two finite DCI-groups $G$ and $H$ of coprime orders, the condition $\Omega(|G|)+\Omega(|H|)\le k$ implies that $G\times H$ is a DCI-group. If $k\ge4$, then there exist finite DCI-groups $G$ and $H$ of coprime orders such that $\Omega(|G|)+\Omega(|H|)\le k$ but $G\times H$ is not a DCI-group. Thus $3$ is the optimal upper bound on the sum $\Omega(|G|)+\Omega(|H|)$.
\end{theorem}

For nontrivial factors, the only nonabelian product that arises in the proof of Theorem~\ref{th:main} is $C_p\times D_{2q}$, where $p,q$ are distinct odd primes and $D_{2q}$ is the dihedral group of order $2q$. Its DCI property also follows from Dobson and Morris~\cite[Theorem 8.6(3)]{dobsonmorris2026} by taking $k_1=2q$ and $k_2=p$. In Lemma~\ref{lem:dihedral} we give a proof that allows us to replace $C_p$ by $C_p^2$ when $q>2p^2$. Together with the abelian classification in~\cite[Theorem 1.3]{KMPS2023}, this shows that the conclusion of Theorem~\ref{th:main} holds for DCI-groups of orders $p^2$ and $2q$ in this range, where $\Omega(|G|)+\Omega(|H|)=4$.

The rest of the paper falls into three sections and is organized as follows. In Section~\ref{sec:prelim} we give the preliminaries needed below. We prove Theorems~\ref{th:main} and~\ref{th:sharp} in Section~\ref{sec:proof}, and finally in Section~\ref{sec:concl} we present the conclusion.

\section{Preliminaries}\label{sec:prelim}

In this section we collect the preliminaries needed in the sequel. We consider only finite groups and their actions on nonempty finite sets. Let $\Aut(G)$ denote the automorphism group of a group $G$, let $Z(G)=\{z\in G:zg=gz\ (g\in G)\}$ denote the center of $G$, and let $\Aut(\Gamma)$ denote the automorphism group of a digraph $\Gamma$. Let $D_{2n}$ denote the dihedral group of order $2n$, put $C_q^2=C_q\times C_q$, and let $\omega(n)$ denote the number of distinct prime factors of $n$, with $\omega(1)=0$. Let $\F_q$ denote the finite field of order $q$, where $q$ is a prime power, let $\varphi$ denote Euler's totient function, and let $\ord(g)$ denote the order of an element $g$. A group $G$ is called a $q$-group if $|G|$ is a power of a prime $q$. Let $P\leq G$ be a $q$-subgroup. If no $q$-subgroup of $G$ properly contains $P$, then $P$ is called a maximal $q$-subgroup, or a Sylow $q$-subgroup of $G$. Let $X$ be a finite group. For $g\in X$, put $L_g(x)=gx$; then $X_L=\{L_g:g\in X\}$ is the left regular representation of $X$. Since $(gx)^{-1}(gy)=x^{-1}y$, the group $X_L$ preserves every Cayley digraph on $X$. We compose permutations from right to left and use right conjugation $U^a=a^{-1}Ua$. For $H\leq K$, let $N_K(H)=\{g\in K:gHg^{-1}=H\}$ denote the normalizer of $H$ in $K$. If every automorphism of $K$ maps $H$ onto itself, then $H$ is called a characteristic subgroup of $K$, written $H\operatorname{char}K$.

Let $\Lambda$ be a finite set of points, let $\Sym(\Lambda)$ denote its symmetric group, and let $K\leq\Sym(\Lambda)$. The orbit and stabilizer of a point $x$ are denoted by $x^K=\{g(x):g\in K\}$ and $\Stab_K(x)=\{g\in K:g(x)=x\}$, respectively. The action is called transitive if, for any $x,y\in\Lambda$, some element of $K$ maps $x$ to $y$; in this case, we also say that $K$ is transitive. An action is called semiregular if all point stabilizers are trivial. A transitive semiregular action is called regular. A partition of $\Lambda$ is a collection of pairwise disjoint nonempty subsets whose union is $\Lambda$. If every element of $K$ maps blocks of a partition $\calB$ to blocks of $\calB$, then $\calB$ is called $K$-invariant, and each member of $\calB$ is called a block. The partition into singletons is called the discrete partition, and the partition with a single block is called the one-block partition. The partition whose blocks are the orbits of a group on $\Lambda$ is called the orbit partition of that group. For a subset $X$ of $\Lambda$, let $\Stab_K(X)=\{g\in K:g(X)=X\}$ denote the setwise stabilizer of $X$. When $X=\{x\}$, this is $\Stab_K(x)$. For a $K$-invariant partition $\calB$, every element of $K$ maps blocks to blocks and therefore induces a permutation of the block set $\calB$. The collection of these permutations is denoted by $K^{\calB}$ and is called the group induced by $K$ on $\calB$; the kernel of this action is $\fix_K(\calB)=\{g\in K:g(B)=B\ (B\in\calB)\}$. The setwise stabilizer of a block $B$ is denoted by $K_B=\Stab_K(B)$. A transitive group is called primitive if its only invariant partitions are the discrete partition and the one-block partition; otherwise, it is called imprimitive. If $K$ is also transitive on the ordered pairs $(x,y)$ of distinct points of $\Lambda$, then $K$ is called doubly transitive. For a subgroup $P\leq K$ such that $g(B)=B$ for every $g\in P$, let $P^B$ denote the permutation group induced by $P$ on $B$.

\begin{lemma}\label{std:orbitstab}
(\cite{DM96})
(Orbit--stabilizer theorem) Let $K\leq\Sym(\Lambda)$ and $x\in\Lambda$. Then $|x^K|=[K:\Stab_K(x)]$.
\end{lemma}

\begin{lemma}\label{std:lagrange}
(\cite{Gorenstein})
(Lagrange's theorem) Let $G$ be a finite group and let $H\leq G$. Then $|H|$ divides $|G|$, and $|G|=|H|\,[G:H]$.
\end{lemma}

\begin{lemma}\label{std:regblocks}
(\cite{wielandt1964})
Let $R\leq\Sym(\Lambda)$ be regular and let $\calB$ be an $R$-invariant partition. For $B\in\calB$, put $H=R_B$. Then\\
(i) $H$ acts regularly on $B$, $|H|=|B|$, and $\fix_R(\calB)=\bigcap_{g\in R}gHg^{-1}$. In particular, $R^{\calB}$ is regular if and only if $H\trianglelefteq R$, and when $R^{\calB}$ is regular, the kernel of the action is $H$.\\
(ii) If $P\trianglelefteq R$ and $P\leq H$, then every block is a union of $P$-orbits. If, in addition, $|P|=|B|$, then $\calB$ is precisely the orbit partition of $P$, and $\fix_R(\calB)=P$.\\
(iii) If $N\leq R$ and $\gcd(|N|,|B|)=1$, then the action of $N$ on the block set is faithful and semiregular. If $|N|=|\calB|$, then this action is regular.
\end{lemma}

\begin{lemma}\label{std:sylow}
(\cite{Gorenstein})
(Sylow's theorem) Let $G$ be a finite group and let $q$ be a prime. Then\\
(i) Sylow $q$-subgroups of $G$ exist. \\
(ii) Every $q$-subgroup of $G$ is contained in a Sylow $q$-subgroup of $G$. \\
(iii) Any two Sylow $q$-subgroups of $G$ are conjugate in $G$.
\end{lemma}
In particular, given two $q$-subgroups $Q_1,Q_2$ of $G$, we may conjugate $Q_2$ within $G$ so that $Q_1$ and $Q_2$ lie in a common Sylow $q$-subgroup.

\begin{lemma}\label{std:coprime-direct}
(\cite{BCM})
Let $G$ and $H$ be finite groups of coprime orders. Then $G\times\{1\}$ and $\{1\}\times H$ are characteristic subgroups of $G\times H$, and $\Aut(G\times H)=\Aut(G)\times\Aut(H)$.
\end{lemma}

\begin{lemma}\label{std:babai}
(\cite{Babai})
Let $\Gamma$ be a Cayley digraph on a group $X$. Then $\Gamma$ has the CI property if and only if all regular subgroups of $\Aut(\Gamma)$ isomorphic to $X$ are conjugate. Here the CI property means that every Cayley digraph on $X$ isomorphic to $\Gamma$ can be obtained from $\Gamma$ by an automorphism of $X$. In this case the connection set of $\Gamma$ is called a CI-subset.
\end{lemma}

For $K\leq\Sym(\Lambda)$, let $K$ act on $\Lambda^3$ by $(x,y,z)\mapsto(gx,gy,gz)$. The group of all point permutations that map each orbit $\mathcal{O}$ of this action onto itself is called the 3-closure of $K$ and is denoted by $K^{(3)}$. Equivalently, $u\in K^{(3)}$ if and only if, for every triple $(x,y,z)$, some $g\in K$ agrees with $u$ on these three points. Repeated coordinates are allowed in this definition. Thus, if $K$ preserves a ternary Cayley coloring $c$, then $K^{(3)}$ also preserves $c$.

Let $\calC$ be a finite set of colors. If a map $c:X^3\to\calC$ satisfies $c(gx,gy,gz)=c(x,y,z)$ for all $g,x,y,z\in X$, then $c$ is called a ternary Cayley coloring with color set $\calC$. Let $c_1,c_2:X^3\to\calC$ be two ternary Cayley colorings. If a bijection $f:X\to X$ satisfies $c_1(x,y,z)=c_2(f(x),f(y),f(z))$, then $f$ is called a color-preserving isomorphism from $c_1$ to $c_2$.

\begin{lemma}\label{std:palfy87}
(\cite{Palfy87})
Let $m$ be a positive integer such that $\gcd(m,\varphi(m))=1$. If $R,T\leq\Sym(m)$ are regular cyclic groups, then there exists $\delta\in\langle R,T\rangle$ such that $T^\delta=R$.
\end{lemma}

\begin{lemma}\label{std:dobson03}
(\cite{Dobson03})
Let $r$ be an odd prime and let $H$ be either $C_{2r}$ or $D_{2r}$. Let $\calC$ be a finite set of colors and let $c_1,c_2:H^3\to\calC$ be two ternary Cayley colorings. If there is a color-preserving isomorphism from $c_1$ to $c_2$, then there exists $\alpha\in\Aut(H)$ such that $c_1(x,y,z)=c_2(\alpha(x),\alpha(y),\alpha(z))$ for all $x,y,z\in H$.
\end{lemma}

\begin{lemma}\label{std:muller}
(\cite{Muller})
Let $r$ and $s$ be odd primes with $r<s$. If $K\leq\Sym(2rs)$ is primitive and contains a permutation consisting of two disjoint cycles of length $rs$, then $K$ is doubly transitive.
\end{lemma}

If a doubly transitive group preserves a loopless digraph, then its arc set is either empty or consists of all ordered pairs of distinct points, since these ordered pairs form a single orbit. Thus the automorphism group of a Cayley digraph that is neither empty nor complete cannot be doubly transitive.

A subgroup $V\leq G$ is called a Hall subgroup if $\gcd(|V|,[G:V])=1$. If $V$ is also a $p$-group for some prime $p$, then it is called a Hall $p$-subgroup. If $V\trianglelefteq G$ and $D\leq G$ satisfies $G=VD$ and $V\cap D=1$, then $D$ is called a complement to $V$.

\begin{lemma}\label{std:sz}
(\cite{Gorenstein})
(Schur--Zassenhaus theorem)
Let $V$ be a normal Hall subgroup of a finite group $G$. Then\\
(i) $V$ has a complement in $G$.\\
(ii) If $V$ is abelian, then any two complements to $V$ in $G$ are conjugate by an element of $V$.\\
(iii) If $V$ is abelian, $D$ is a complement to $V$ in $G$, and $E\leq G$ satisfies $\gcd(|E|,|V|)=1$, then there exists $v\in V$ such that $E^v\leq D$.
\end{lemma}

For a prime $s$, the group of maps $t\mapsto t+b$ ($b\in\F_s$) on $\F_s$ is called the translation group of $\F_s$.

\begin{lemma}\label{std:affine}
Let $s$ be a prime. A bijection $f:\F_s\to\F_s$ that conjugates the translation group of $\F_s$ to itself has the form $t\mapsto at+b$, where $a\in\F_s^\times$ and $b\in\F_s$.
\end{lemma}
\begin{proof}
Let $T=\{\tau_b:b\in\F_s\}$ be the translation group of $\F_s$, where $\tau_b(t)=t+b$. Suppose that a bijection $f:\F_s\to\F_s$ satisfies $f^{-1}Tf=T$. Then, for each $b\in\F_s$, there exists $\psi(b)\in\F_s$ such that $f^{-1}\tau_bf=\tau_{\psi(b)}$, that is, $f(t+\psi(b))=f(t)+b$ for $t\in\F_s$.
Put $y=\psi(b)$. Then $b=f(y)-f(0)$, so $f(t+y)=f(t)+f(y)-f(0)$ for all $t,y\in\F_s$. Put $g(t)=f(t)-f(0)$. Then $g(t+y)=g(t)+g(y)$, so $g$ is additive. Every element of $\F_s$ is an integer multiple of $1$, and hence $g(t)=g(1)t$. Since $f$ is bijective, $g(1)\ne0$. Therefore $f(t)=g(1)t+f(0)$.
\end{proof}

\begin{lemma}\label{std:crt}
(\cite{Ore1952})
Let $m_i$ be positive integers and let $a_i$ be integers $(1\leq i\leq t)$. Then the congruences $x\equiv a_i\pmod{m_i}$ have a simultaneous solution if and only if $a_i\equiv a_j\pmod{\gcd(m_i,m_j)}$ for all $1\leq i<j\leq t$.
\end{lemma}

When elements of a cyclic group are represented by exponents, cosets of subgroups correspond to congruence classes. Thus, if any two members of a family of nonempty cosets of subgroups of a finite cyclic group intersect, then the whole family has nonempty intersection.

\begin{lemma}\label{lem:qr}
(\cite{Gorenstein})
Let $q$ and $r$ be primes with $q<r$, and let $L$ be a nonabelian group of order $qr$. Then $L$ has a unique Sylow $r$-subgroup and $L\cong C_r\rtimes C_q$, where $C_q$ acts by multiplication by an element $c\in(\Z/r\Z)^\times$ of order $q$. In particular, if $q=2$, then $L\cong D_{2r}$.
\end{lemma}

\begin{lemma}\label{std:muzychuk}
(\cite{Muzychuk})
Let $m$ be a positive integer. Then $C_m$ is a DCI-group if and only if $m=2^eu$, where $0\leq e\leq2$ and $u$ is an odd square-free integer.
\end{lemma}

\begin{lemma}\label{std:km}
(\cite{KM})
Let $p,q$ be distinct primes. Then $C_p^2\times C_q$ is a DCI-group.
\end{lemma}

\begin{lemma}\label{std:cprime}
(\cite{Djokovic1970})
Every cyclic group of prime order is a DCI-group.
\end{lemma}

\begin{lemma}\label{std:a4}
(\cite{DMS2015})
The alternating group $A_4$ of degree four is a DCI-group.
\end{lemma}

\begin{lemma}\label{std:odd-dci}
(\cite{Palfy})
Every finite DCI-group of odd order is abelian.
\end{lemma}

\begin{lemma}\label{std:pq-groups}
(\cite{Gorenstein})
Let $q,r$ be primes and let $L$ be a finite group. Then\\
(i) If $q\ne r$, $|L|=qr$, and $L$ is abelian, then $L$ is cyclic.\\
(ii) If $|L|=q^2$, then $L\cong C_{q^2}$ or $L\cong C_q^2$.
\end{lemma}

\begin{lemma}\label{std:ff-mult}
(\cite[Theorem 2.8]{Lidlniederreiter})
The multiplicative group of a finite field is cyclic.
\end{lemma}

\section{Proofs of Theorems~\ref{th:main} and~\ref{th:sharp}}\label{sec:proof}

In this section we prove Theorems~\ref{th:main} and~\ref{th:sharp}. Before proving Theorem~\ref{th:main} we establish two lemmas, and then we prove Theorem~\ref{th:sharp}.

\begin{lemma}\label{lem:blocks}
Let $X=C_p\times D_{2q}$, where $p,q$ are distinct odd primes. Let $\Gamma$ be a Cayley digraph on $X$ whose connection set is neither empty nor equal to $X\setminus\{1\}$. Let $R,U\leq\Aut(\Gamma)$ be two regular subgroups isomorphic to $X$. Set $r=\min(p,q)$, $s=\max(p,q)$, and $n=rs$. Then there exists an element $g\in\langle R,U\rangle$ such that, after replacing $U$ by $U^g$, the groups $R_s$ and $U_s$ have the same orbit partition $\calE$, and $\calE$ satisfies the following conditions:\\
(i) $\calE$ is invariant under $\langle R,U\rangle$ and consists of $2r$ blocks, each of size $s$.\\
(ii) For every $B\in\calE$, $R_s^B=U_s^B$, and this common group is a cyclic regular group of order $s$ on $B$.\\
(iii) The order of $\langle R,U\rangle^{\calE}$ is coprime to $s$.
\end{lemma}
\begin{proof}
Write $D_{2q}=\langle u\rangle\langle v\rangle$, where $u$ has order $q$, $v$ has order $2$, and $vuv^{-1}=u^{-1}$. In $D_{2q}$, the element $u^i$ has order $1$ or $q$, whereas $u^iv$ has order $2$. Since $(a,u^i)$ belongs to $C_p\times C_q$, its order divides $pq$ and is therefore odd, as $p,q$ are odd primes. Moreover, $vuv^{-1}=u^{-1}$ and $v^2=1$ give $(u^iv)^2=1$, so $(a,u^iv)^2=(2a,1)$. Since $p$ is odd, $2a$ has order $1$ or $p$. The projection of $(a,u^iv)$ onto $D_{2q}$ is $u^iv$, which has order $2$. The order of an element is a multiple of the order of each of its homomorphic images, so $(a,u^iv)$ has even order. If an element has even order and its square has order $1$ or $p$, then its order is $2$ or $2p$. Thus the elements of odd order in $X$ are precisely those in $C_p\times C_q$, which has index $2$ in $X$. Since $p,q$ are coprime, the Chinese remainder theorem gives $C_p\times C_q\cong C_{pq}$, so $C_p\times C_q$ is cyclic. Set $M=C_p\times C_q$. Automorphisms preserve element orders, and $M$ consists of all elements of odd order in $X$. Hence $\alpha(M)=M$ for every $\alpha\in\Aut(X)$, so $M$ is characteristic in $X$. Since $M$ is cyclic, it has a unique subgroup of order $\ell$ for each $\ell\in\{r,s\}$. As $\ell^2\nmid|X|=2rs$, every Sylow $\ell$-subgroup of $X$ has order $\ell$. Its nonidentity elements all have order $\ell$ and therefore belong to the unique subgroup of order $\ell$ in $M$. Since a subgroup of prime order is generated by any of its nonidentity elements, every Sylow $\ell$-subgroup of $X$ equals this subgroup. Thus the Sylow $\ell$-subgroup of $X$ is unique. Consequently, this subgroup is characteristic in $X$. For the regular subgroup $R$ isomorphic to $X$, choose an isomorphism $\varphi:R\to X$ and set $R_M=\varphi^{-1}(M)$. Since $M$ is characteristic in $X$, the subgroup $R_M$ is independent of the choice of $\varphi$: any two such isomorphisms differ by an automorphism of $X$, and that automorphism preserves $M$. Isomorphisms preserve element orders, and $M$ consists of all elements of odd order in $X$, so $R_M$ consists of all elements of odd order in $R$. Automorphisms also preserve element orders, so $R_M$ is characteristic in $R$. Write $M=\langle m\rangle$. Every element of $M$ has the form $m^k$, whose image under $\varphi^{-1}$ is $\varphi^{-1}(m)^k$. Thus every element of $R_M$ is a power of $\varphi^{-1}(m)$, that is, $R_M=\langle\varphi^{-1}(m)\rangle$. Hence $R_M$ is generated by a single element and is cyclic. Since $\varphi$ maps every subgroup of order $\ell$ in $R_M$ to a subgroup of order $\ell$ in $M$, and $M$ has a unique such subgroup, $R_M$ also has a unique subgroup of order $\ell$, denoted by $R_\ell$. The group $R_\ell$ is cyclic of order $\ell$, and all its nonidentity elements have order $\ell$. Conversely, the image under $\varphi$ of every element of order $\ell$ in $R$ is an element of order $\ell$ in $M$ and hence belongs to the unique subgroup of order $\ell$ in $M$. Therefore the original element belongs to $R_\ell$. Thus $R_\ell$ contains every element of order $\ell$ in $R$, and all its nonidentity elements have order $\ell$. Moreover, $\ell^2\nmid|R|=2rs$, so every Sylow $\ell$-subgroup of $R$ has order $\ell$, and all its nonidentity elements have order $\ell$ and therefore lie in $R_\ell$. Since a subgroup of prime order is generated by any of its nonidentity elements, every Sylow $\ell$-subgroup of $R$ equals $R_\ell$. Thus $R_\ell$ is the unique Sylow $\ell$-subgroup of $R$. Since $R_\ell$ is the unique subgroup of order $\ell$ in $R_M$, it is characteristic in $R_M$. Since $R_M$ is characteristic in $R$, we have $\alpha(R_M)=R_M$ for every $\alpha\in\Aut(R)$. Thus $\alpha(R_\ell)$ is a subgroup of order $\ell$ in $R_M$. As $R_\ell$ is the only such subgroup, $\alpha(R_\ell)=R_\ell$, so $R_\ell$ is characteristic in $R$. For $U$, choose an isomorphism $\psi:U\to X$ and set $U_M=\psi^{-1}(M)$. Since $M$ is characteristic in $X$ and consists of all elements of odd order in $X$, the subgroup $U_M$ is independent of the choice of $\psi$ and consists of all elements of odd order in $U$. Automorphisms preserve element orders, so $U_M$ is characteristic in $U$. Since $\psi$ maps every subgroup of order $\ell$ in $U_M$ to a subgroup of order $\ell$ in $M$, and $M$ has only one subgroup of order $\ell$, $U_M$ also has only one subgroup of order $\ell$, denoted by $U_\ell$. Since $M$ is cyclic, $U_M$ is cyclic. Isomorphisms preserve element orders, and $U_M$ consists of all elements of odd order in $U$, so every element of order $\ell$ in $U$ belongs to $U_\ell$. Moreover, $\ell^2\nmid|U|=2rs$, so every Sylow $\ell$-subgroup of $U$ has order $\ell$, and all its nonidentity elements have order $\ell$ and therefore lie in $U_\ell$. Since a subgroup of prime order is generated by any of its nonidentity elements, every Sylow $\ell$-subgroup of $U$ equals $U_\ell$; thus $U_\ell$ is the unique Sylow $\ell$-subgroup of $U$. For every $\alpha\in\Aut(U)$, we have $\alpha(U_M)=U_M$, so $\alpha(U_\ell)$ is a subgroup of order $\ell$ in $U_M$. As this subgroup is unique, $\alpha(U_\ell)=U_\ell$, and hence $U_\ell$ is characteristic in $U$.

Set $U_0=U$ and $Y_0=\langle R,U\rangle$. We conjugate $U$ in successive steps, choosing each conjugating element from the group obtained at the preceding step, so that the final conjugating element still lies in $Y_0$. Suppose that $i\ge0$ and that $U_i$ and $Y_i=\langle R,U_i\rangle$ have been defined. Choose $y_i\in Y_i$, and set $U_{i+1}=U_i^{y_i}$ and $Y_{i+1}=\langle R,U_{i+1}\rangle$.
Since $U_i\leq Y_i$ and $y_i\in Y_i$, we have $U_{i+1}\leq Y_i$, and hence $Y_{i+1}\leq Y_i$. Conjugation in $\Aut(\Gamma)$ maps a regular subgroup isomorphic to $X$ to another regular subgroup isomorphic to $X$, so $U_{i+1}$ is again a regular subgroup of $\Aut(\Gamma)$ isomorphic to $X$. If $y_i$ is specified only in the group induced by $Y_i$ on a block system, choose a preimage in $Y_i$, still denoted by $y_i$; this element has the same action on the blocks. From $Y_{i+1}\leq Y_i$ and $U_{i+1}=U_i^{y_i}$, induction gives $Y_i\leq Y_0$ and $U_i=U_0^{g_i}$, where $g_i=y_0y_1\cdots y_{i-1}\in Y_0$, with the convention $g_0=1$ when $i=0$. Thus $U_i$ is a conjugate of $U_0$ in $Y_0$. To simplify notation, we write $U$ and $Y$ for $U_i$ and $Y_i$, omitting the subscript $i$. For any subgroup $H\leq\Aut(\Gamma)$ and any block $B\in\calE$, we denote by $H_B$ the setwise stabilizer of $B$ in $H$.

We first establish two facts.

Fact 1. If $\calE$ is the orbit partition of both $R_s$ and $U_s$, then $\calE$ is invariant under $Y$.

\begin{proof}[Proof of Fact 1]
\renewcommand{\qedsymbol}{}

Since $R_s\operatorname{char}R$, we have $rgr^{-1}\in R_s$ for $r\in R$ and $g\in R_s$. Hence $r(x^{R_s})=\{r(g(x)):g\in R_s\}=\{(rgr^{-1})(r(x)):g\in R_s\}=r(x)^{R_s}\in\calE$. Since $U_s\operatorname{char}U$, we have $ugu^{-1}\in U_s$ for $u\in U$ and $g\in U_s$. Hence $u(x^{U_s})=\{u(g(x)):g\in U_s\}=\{(ugu^{-1})(u(x)):g\in U_s\}=u(x)^{U_s}\in\calE$. Thus both $R$ and $U$ permute the blocks of $\calE$, and so does $Y=\langle R,U\rangle$. This proves Fact 1.
\end{proof}

Fact 2. If $B$ is an orbit of both $R_s$ and $U_s$ and $|B|=s$, then $R_s^B$ and $U_s^B$ are both transitive groups of order $s$ on $B$.

\begin{proof}[Proof of Fact 2]
\renewcommand{\qedsymbol}{}

We have $|R|=|U|=2rs$, and $R_s$ and $U_s$ are Sylow $s$-subgroups of $R$ and $U$, respectively, so $|R_s|=|U_s|=s$. Since $R$ is regular, its subgroup $R_s$ is semiregular. As $B$ is an $R_s$-orbit, Lemma~\ref{std:orbitstab} gives $|B|=|R_s|=s$ and $\Stab_{R_s}(x)=1$ for $x\in B$. Thus the action of $R_s$ on $B$ is transitive and has trivial kernel, and $|R_s^B|=s$. Moreover, $B$ is also a $U_s$-orbit, and $U_s$ is semiregular. Hence Lemma~\ref{std:orbitstab} gives $|B|=|U_s|=s$ and $\Stab_{U_s}(x)=1$ for $x\in B$. Thus the action of $U_s$ on $B$ is transitive and has trivial kernel, and $|U_s^B|=s$. If, in addition, $R_s,U_s\leq P$ and $P$ leaves $B$ invariant, then $R_s^B,U_s^B\leq P^B$. This proves Fact 2.
\end{proof}

For clarity, we first outline the proof. Assume that $R_s$ and $U_s$ lie in a common Sylow $s$-subgroup $P$ and that every orbit of $P$ has length $s$. Then the orbit partition of $P$ consists of $2r$ blocks of size $s$. Since every $R_s$-orbit and every $U_s$-orbit has length $s$ and is contained in a $P$-orbit, the orbit partition of $P$ is the orbit partition of both $R_s$ and $U_s$; by Fact 1 it is invariant under $Y$, so (i) holds. For each block $B$, the groups $R_s^B$ and $U_s^B$ are transitive groups of order $s$ and lie in the $s$-subgroup $P^B$ of $\Sym(B)$. Since $s$ occurs only once in $s!$, the order of $P^B$ divides $s$; hence $R_s^B=U_s^B=P^B$, proving (ii). When $s>2r$, the group induced on the $2r$ blocks embeds in $\Sym(2r)$; all prime divisors of its order are at most $2r<s$, so its order is coprime to $s$, and (iii) also holds. By Lemma~\ref{std:sylow}, choose a Sylow $s$-subgroup $P$ of $Y$ containing $R_s$, and a Sylow $s$-subgroup $Q$ of $Y$ containing $U_s$. Then there exists $y\in Y$ such that $Q^y=P$, and hence $U_s^y\leq P$. Replace $U$ by $U^y$, still denoted by $U$. If $s>2r$, then $s^2>2rs$, so every orbit of $P$ has length $s$. If $r<s<2r$, however, $P$ may have orbits of length $s^2$, and a separate argument is needed. We consider the two cases $s>2r$ and $r<s<2r$.

First suppose that $s>2r$. For any point $x$, Lemma~\ref{std:orbitstab} gives $|x^P|=[P:\Stab_P(x)]$. Since $P$ is an $s$-group, Lemma~\ref{std:lagrange} shows that this index divides $|P|$, so $|x^P|$ is a power of $s$. Thus every orbit of $P$ has length a power of $s$. Since $R_s\leq R$ and $R$ is regular, $R_s$ is semiregular, so every $R_s$-orbit $x^{R_s}=\{g(x):g\in R_s\}$ has length $s$. Since $R_s\leq P$, we have $x^{R_s}\subseteq x^P$ for every $x$. Thus each $P$-orbit $x^P$ contains an $R_s$-orbit of length $s$, and hence $|x^P|\geq s$. On the other hand, the length of a $P$-orbit is at most the total number $2rs$ of points, and $s>2r$ gives $2rs<s^2$. Therefore every orbit of $P$ has length a power of $s$ satisfying $s\leq s^k<s^2$, so its length is $s$. Consequently, the orbit partition $\calE$ of $P$ consists of $2rs/s=2r$ blocks, each of size $s$. For any point $x$, we have $x^{R_s}\subseteq x^P$ and $|x^{R_s}|=s=|x^P|$, so $x^{R_s}=x^P$. Hence $\calE$ is the orbit partition of $R_s$. Since $U_s\leq U$ and $U$ is regular, $U_s$ is semiregular, and hence $|x^{U_s}|=s$. As $U_s\leq P$, we have $x^{U_s}\subseteq x^P$, so $x^{U_s}=x^P$. Thus $\calE$ is also the orbit partition of $U_s$.

By Fact 1, $\calE$ is invariant under $Y$.
Fix $B\in\calE$. By Fact 2, $R_s^B$ and $U_s^B$ are both transitive groups of order $s$ on $B$. Since $B$ is a $P$-orbit, $P$ fixes $B$ setwise; together with $R_s,U_s\leq P$, this gives $R_s^B,U_s^B\leq P^B$. The group $P^B$ is an $s$-subgroup of $\Sym(B)$, so $|P^B|$ is a power of $s$ and, by Lemma~\ref{std:lagrange}, divides $|\Sym(B)|=s!$. Since the prime factor $s$ occurs with multiplicity $1$ in $s!$, the order $|P^B|$ divides $s$. As $|R_s^B|=|U_s^B|=s$, it follows that $R_s^B=P^B=U_s^B$. This common group has prime order $s$. By Lemma~\ref{std:lagrange}, the order of each nonidentity element divides $s$ and is not $1$, and therefore equals $s$. Thus every nonidentity element generates the group, so the group is cyclic. It is transitive on $B$ and has order $|B|$, so Lemma~\ref{std:orbitstab} shows that its point stabilizers are trivial. Hence it is regular on $B$.
Finally, $\calE$ has $2r$ blocks, so $Y^{\calE}\leq\Sym(2r)$. Its order therefore divides $(2r)!$, and all its prime divisors are at most $2r$. Consequently, its order is coprime to $s$.

Now suppose that $r<s<2r$. In this case, taking the orbit partition of $P$ directly does not ensure that each block has exactly $s$ points. We therefore first prove that $Y$ is imprimitive and then, after suitable conjugations of $U$, obtain two blocks of size $rs$, each of which we subdivide into $r$ blocks of size $s$. Suppose, to the contrary, that $Y$ is primitive. Since $R$ is regular on the vertex set, its subgroup $R_M$ is semiregular, and $R_M$ is cyclic of order $rs$. Choose a generator $g$ of $R_M$. Since $g$ has order $rs$ and $R_M$ is semiregular, every orbit of $g$ has length $rs$. There are $2rs$ vertices, so $g$ has exactly two orbits, each of length $rs$. Since $g\in R_M\leq Y$, the group $Y$ contains a permutation consisting of two disjoint cycles of length $rs$. Lemma~\ref{std:muller} therefore implies that $Y$ is doubly transitive. However, $\Gamma$ has no loops, so its arc set $A$ consists of ordered pairs of distinct points. Moreover, $Y=\langle R,U\rangle$ and $R,U\leq\Aut(\Gamma)$, so $A$ is invariant under $Y$. Since $Y$ is doubly transitive, all ordered pairs of distinct points form a single orbit. Thus $A$ is either empty or the set of all ordered pairs of distinct points, that is, $S=\emptyset$ or $S=X\setminus\{1\}$. This contradicts the hypothesis. Hence $Y$ is imprimitive and admits a nontrivial invariant partition $\calB$.

To obtain two blocks each of size $n$, let $\calB$ be a nontrivial invariant partition for $Y$, let $B$ be one of its blocks, and set $m=|B|$. Since $Y$ is transitive on the vertex set and $\calB$ is invariant under $Y$, the induced action of $Y$ on the blocks is also transitive. Indeed, for $B,B'\in\calB$, choose $x\in B$ and $x'\in B'$. By transitivity, there exists $g\in Y$ such that $g(x)=x'$. Then $g(B)$ is the block containing $x'$, so $g(B)=B'$. Hence $|B'|=|g(B)|=|B|$, and all blocks have the same size. If there are $b$ blocks, then $2rs=mb$. Since $\calB$ is neither the discrete partition nor the one-block partition, we have $b\ge2$ and $m\ge2$, so $m$ is a proper divisor of $2rs$. Since $r$ and $s$ are odd primes with $r<s$, the divisors of $2rs$ are $1,2,r,s,2r,2s,n,2n$. Excluding $1$ and $2n$ gives $m\in\{2,r,s,2r,2s,n\}$. If $m=n$, then the two blocks of $\calB$ each have size $n$, giving the desired partition. We treat the remaining three types of block size, $m=\ell$, $m=2\ell$, and $m=2$, separately, where $\ell\in\{r,s\}$.

Suppose that $m=\ell$, where $\ell\in\{r,s\}$. Since $\calB$ is $Y$-invariant, it is invariant under both $R$ and $U$. By Lemma~\ref{std:regblocks}, $R_B$ is regular on $B$, and $|R_B|=|B|=\ell$. Since $R_B$ is a subgroup of order $\ell$ in $R$, and $R$ has a unique such subgroup, $R_B=R_\ell$. As $R_B$ is transitive on $B$, the block $B$ is an $R_\ell$-orbit. For $U$, Lemma~\ref{std:regblocks} shows that $U_B$ is regular on $B$ and $|U_B|=|B|=\ell$. Since $U_B$ is a subgroup of order $\ell$ in $U$, and $U$ has a unique such subgroup, $U_B=U_\ell$. As $U_B$ is transitive on $B$, the block $B$ is also a $U_\ell$-orbit. Thus $\calB$ is the orbit partition of both $R_\ell$ and $U_\ell$.
Set $t=n/\ell$, the other member of $\{r,s\}$, which is again an odd prime. The partition $\calB$ has $2t$ blocks. We use an overline to denote the induced permutation image on the block system. Since $R_B=R_\ell\trianglelefteq R$, Lemma~\ref{std:regblocks}(i) gives $\fix_R(\calB)=\bigcap_{g\in R}gR_\ell g^{-1}=R_\ell$, and $\overline R$ is regular. Since there are $2t$ blocks, $\overline R$ is a regular group of degree $2t$. As $U_B=U_\ell\trianglelefteq U$, Lemma~\ref{std:regblocks}(i) gives $\fix_U(\calB)=U_\ell$, so $\overline U$ is also a regular group of degree $2t$. Since $R_B=R_\ell\leq R_M$, the setwise stabilizer of $B$ in $R_M$ is $R_M\cap R_B=R_M\cap R_\ell=R_\ell$, and $|R_M|/|R_\ell|=t$. Hence $\overline{R_M}$ is a cyclic group of order $t$ whose stabilizer of every block of $\calB$ is trivial, so it acts semiregularly on $\calB$. Similarly, $U_B=U_\ell\leq U_M$ implies that the setwise stabilizer of every block in $U_M$ is $U_\ell$, and $|U_M|/|U_\ell|=t$, so $\overline{U_M}$ is also a cyclic group of order $t$ and acts semiregularly on $\calB$. Since $U_M$ is characteristic in $U$, it is normal in $U$; therefore $\overline{U_M}$ is normal in $\overline U$. Choose a Sylow $t$-subgroup $P$ of $\overline Y$ containing $\overline{R_M}$; such a subgroup exists because $\overline{R_M}$ is a $t$-subgroup. The group $\overline{U_M}$ is contained in some Sylow $t$-subgroup $Q$ of $\overline Y$, and Lemma~\ref{std:sylow} gives an element $\overline k\in\overline Y$ such that $Q^{\overline k}=P$. Choose a preimage $k\in Y$ of $\overline k$, conjugate $\overline U$ by $\overline k$ and $U$ by $k$, and retain the notation $U$. Then both $\overline{R_M}$ and the new $\overline{U_M}$ lie in $P$. For any block $C$ of $\calB$, its $\overline{R_M}$-orbit is contained in its $P$-orbit. As $\overline{R_M}$ is semiregular of order $t$, every such orbit has length $t$, so $|C^P|\geq t$. Moreover, $P$ is a $t$-group acting on $2t$ blocks, so each orbit of $P$ has length a power of $t$ not exceeding $2t<t^2$. Hence every $P$-orbit has length $t$. Thus the orbit partition of $P$ consists of two orbits of size $t$, and every $\overline{R_M}$-orbit equals a $P$-orbit. Since the new $\overline{U_M}$ also lies in $P$ and is semiregular of order $t$, its orbits also have length $t$ and are contained in $P$-orbits, so they too equal the $P$-orbits. Hence the orbit partition of $P$ is the orbit partition of both $\overline{R_M}$ and $\overline{U_M}$. The group $R_M$ is characteristic in $R$, hence normal in $R$; taking images on the block system, $\overline R$ normalizes $\overline{R_M}$. Thus $\overline R$ maps every $\overline{R_M}$-orbit to another $\overline{R_M}$-orbit, and these are exactly the $P$-orbits. Moreover, $U_M$ is characteristic in $U$, hence normal in $U$; therefore $\overline U$ normalizes $\overline{U_M}$. Thus $\overline U$ maps every $\overline{U_M}$-orbit to another $\overline{U_M}$-orbit, and these orbits are exactly the $P$-orbits, so $\overline U$ also permutes the $P$-orbits. Merging the $t$ blocks of $\calB$ in each $P$-orbit therefore gives a $Y$-invariant partition with two blocks, each containing $\ell t=n$ points.

Suppose that $m=2\ell$, where $\ell\in\{r,s\}$. Since $\calB$ is $Y$-invariant, it is invariant under both $R$ and $U$. By Lemma~\ref{std:regblocks}, we have $|R_B|=2\ell$ for every $B\in\calB$. By Lemma~\ref{std:sylow}, $R_B$ contains a subgroup of order $\ell$. Since $R$ has a unique such subgroup, it must be $R_\ell$. Hence $R_\ell$ stabilizes every block. For $U$, Lemma~\ref{std:regblocks} shows that $U_B$ is regular on $B$ and $|U_B|=2\ell$. By Lemma~\ref{std:sylow}, $U_B$ contains a subgroup of order $\ell$. Since $U$ has a unique such subgroup, it must be $U_\ell$, so $U_\ell$ stabilizes every block. Thus both $R_\ell$ and $U_\ell$ lie in $F=\fix_Y(\calB)$.
Choose a Sylow $\ell$-subgroup $P$ of $F$ containing $R_\ell$, and a Sylow $\ell$-subgroup $Q$ of $F$ containing $U_\ell$. Then Lemma~\ref{std:sylow} gives an element $f\in F$ such that $Q^f=P$, and hence $U_\ell^f\leq P$. Conjugate $U$ by $f$, retaining the notation $U$. Then $U_\ell$ is replaced by $U_\ell^f$, and both $U_\ell^f$ and $R_\ell$ lie in $P$. Since the conjugating element fixes every block setwise, $\calB$ remains invariant under the conjugated group $U$. The group $P$ is an $\ell$-group, so its orbits on each block of size $2\ell$ have lengths that are powers of $\ell$ and do not exceed $2\ell<\ell^2$. Since $R_\ell\leq P$ and $R_\ell$ is semiregular, every $R_\ell$-orbit has length $\ell$ and is contained in a $P$-orbit. Hence $|x^P|\geq\ell$. Thus every orbit of $P$ has length a power of $\ell$ satisfying $\ell\leq\ell^k<\ell^2$, and therefore has length $\ell$. Consequently, the orbit partition $\calB'$ of $P$ refines $\calB$. Since both $R_\ell$ and $U_\ell$ have order $\ell$, every orbit of either group has length $\ell$. For each $x$, we have $x^{R_\ell}\subseteq x^P$ and $|x^{R_\ell}|=\ell=|x^P|$, so $x^{R_\ell}=x^P$. We also have $x^{U_\ell}\subseteq x^P$ and $|x^{U_\ell}|=\ell=|x^P|$, so $x^{U_\ell}=x^P$. Hence $\calB'$ is the orbit partition of both $R_\ell$ and $U_\ell$. Since $R_\ell\operatorname{char}R$, we have $rgr^{-1}\in R_\ell$ for $r\in R$ and $g\in R_\ell$, and hence $r(x^{R_\ell})=r(x)^{R_\ell}\in\calB'$. Also $U_\ell\operatorname{char}U$ gives $ugu^{-1}\in U_\ell$ for $u\in U$ and $g\in U_\ell$, so $u(x^{U_\ell})=u(x)^{U_\ell}\in\calB'$. Thus $\calB'$ is invariant under both $R$ and $U$, and hence under $Y$. Since the blocks of $\calB'$ have prime size $\ell$, there are $2t$ blocks, and $\calB'$ is the orbit partition of both $R_\ell$ and $U_\ell$. For every $C\in\calB'$, Lemma~\ref{std:regblocks}(i) gives $|R_C|=|U_C|=\ell$, and the uniqueness of the subgroups of order $\ell$ in $R$ and $U$ gives $R_C=R_\ell$ and $U_C=U_\ell$. We use a tilde to denote the induced permutation images on $\calB'$. Then the kernel of the action of $R_M$ on $\calB'$ is $R_M\cap R_\ell=R_\ell$, so $|\widetilde{R_M}|=|R_M|/|R_\ell|=t$; similarly, $|\widetilde{U_M}|=t$. Since the setwise stabilizer of every block in $R_M$ and $U_M$ is $R_\ell$ and $U_\ell$, respectively, both $\widetilde{R_M}$ and $\widetilde{U_M}$ act semiregularly on the $2t$ blocks. Choose a Sylow $t$-subgroup $\widetilde P$ of $\widetilde Y$ containing $\widetilde{R_M}$, and a Sylow $t$-subgroup $\widetilde Q$ of $\widetilde Y$ containing $\widetilde{U_M}$. By Lemma~\ref{std:sylow}, there exists $\widetilde y\in\widetilde Y$ such that $\widetilde Q^{\widetilde y}=\widetilde P$. Choose a preimage $y\in Y$ of $\widetilde y$ and conjugate $U$ by $y$, retaining the notation $U$; then the new $\widetilde{U_M}$ is contained in $\widetilde P$. Since $\widetilde P$ is a $t$-group acting on $2t$ blocks, every $\widetilde P$-orbit has size $t$, and the orbits of $\widetilde{R_M}$ and $\widetilde{U_M}$ also have size $t$ and are contained in $\widetilde P$-orbits; hence they all coincide with the $\widetilde P$-orbits. Merging the $t$ blocks of $\calB'$ in each $\widetilde P$-orbit gives a $Y$-invariant partition with two blocks, each containing $\ell t=n$ points.

Suppose that $m=2$. Then $\calB$ has $n$ blocks. By Lemma~\ref{std:regblocks}(i), we have $|R_B|=2$ for every block $B$. The setwise stabilizer of $B$ in $R_M$ is $R_M\cap R_B$, whose order divides both $|R_M|=n$ and $2$. Since $n$ is odd, this order is $1$. Thus the stabilizer of every block in $R_M$ is trivial. Hence $R_M$ is semiregular on the block system, and every orbit has length $|R_M|=n$. Since there are $n$ blocks, $R_M$ is transitive, and hence regular, on the block system. Thus $\overline{R_M}$ is a regular cyclic group of degree $n$. For $U$, Lemma~\ref{std:regblocks}(i) gives $|U_B|=2$. The setwise stabilizer of $B$ in $U_M$ is $U_M\cap U_B$, whose order divides both $|U_M|=n$ and $2$, and is therefore $1$. Thus the stabilizer of every block in $U_M$ is trivial, so $U_M$ is semiregular on the block system, with every orbit of length $|U_M|=n$. Since there are $n$ blocks, $U_M$ is transitive, and hence regular, on the block system. Thus $\overline{U_M}$ is also a regular cyclic group of degree $n$.
If $r\mid s-1$, then $0<s-1<2r$ gives $s-1=r$, contrary to $s$ being odd. Hence $r\nmid s-1$. Moreover, $0<r-1<s$, so $s\nmid r-1$. Since neither $r$ nor $s$ divides $(r-1)(s-1)$, and since $\varphi(n)=(r-1)(s-1)$ because $n=rs$ with $r,s$ distinct primes, we obtain $\gcd(n,\varphi(n))=\gcd(rs,(r-1)(s-1))=1$. Since $\overline{R_M}$ and $\overline{U_M}$ are both regular cyclic groups of degree $n$ and $\langle\overline{R_M},\overline{U_M}\rangle\leq\overline Y$, Lemma~\ref{std:palfy87} applied with $m=n$ gives an element $\overline y\in\overline Y$ such that $\overline{U_M}^{\overline y}=\overline{R_M}$. Choose a preimage $y\in Y$ of $\overline y$ and conjugate $U$ by $y$, retaining the notation $U$. Then $\overline{U_M}=\overline{R_M}$. Denote this regular cyclic group of degree $n$ by $C$. Since $R_M$ and $U_M$ are characteristic in $R$ and $U$, respectively, they are normal subgroups, and the image of a normal subgroup under a homomorphism is normal; hence their common image $C$ on the block system is normal in both $\overline R$ and $\overline U$. The group $C$ is cyclic, so it has a unique subgroup of order $r$, which is therefore characteristic in $C$. Since $C$ is normal in both $\overline R$ and $\overline U$, this subgroup is also normal in both groups. Thus every element of $\overline R$ or $\overline U$ maps each orbit of this subgroup to another orbit, so both groups preserve its orbit partition. Because the action of this subgroup is a restriction of the regular action of $C$, each orbit consists of $r$ blocks of size $2$, and hence contains $2r$ points. Denote this orbit partition by $\calB''$; it is invariant under $Y$, its blocks have size $2r$, and it has $s$ blocks in total. Moreover, the subgroup of order $r$ in $C$ is the image of both $R_r$ and $U_r$ on the block set, so $R_r$ and $U_r$ both stabilize every block of $\calB''$. Choose a Sylow $r$-subgroup $P_1$ of $\fix_Y(\calB'')$ containing $R_r$, and a Sylow $r$-subgroup $Q_1$ containing $U_r$. By Lemma~\ref{std:sylow}, after conjugating $U$ by an element of $\fix_Y(\calB'')$, we may assume that $R_r,U_r\leq P_1$. Then every orbit of $P_1$ on a block of size $2r$ has size $r$, and its orbit partition $\calB'''$ is a $Y$-invariant partition with $2s$ blocks of size $r$, which is the orbit partition of both $R_r$ and $U_r$. Put $\Delta=\calB'''$ and use a hat to denote the induced permutation images on $\Delta$. For every $D\in\Delta$, Lemma~\ref{std:regblocks}(i) gives $|R_D|=|U_D|=r$, so $R_D=R_r$ and $U_D=U_r$. Hence the kernel of the action of $R_M$ on $\Delta$ is $R_M\cap R_r=R_r$, so $\widehat{R_M}$ is a cyclic group of order $s$; similarly, the kernel of the action of $U_M$ on $\Delta$ is $U_M\cap U_r=U_r$, so $\widehat{U_M}$ is also a cyclic group of order $s$. Since the setwise stabilizer of every block in $R_M$ and $U_M$ is $R_r$ and $U_r$, respectively, both $\widehat{R_M}$ and $\widehat{U_M}$ act semiregularly on the $2s$ blocks. Let $\widehat Y$ be the image of $Y$ in $\Sym(\Delta)$. Choose a Sylow $s$-subgroup $\widehat P$ of $\widehat Y$ containing $\widehat{R_M}$, and a Sylow $s$-subgroup $\widehat Q$ of $\widehat Y$ containing $\widehat{U_M}$. By Lemma~\ref{std:sylow}, there exists $\widehat y\in\widehat Y$ such that $\widehat Q^{\widehat y}=\widehat P$. Choose a preimage $y\in Y$ of $\widehat y$ and conjugate $U$ by $y$, retaining the notation $U$; then the new $\widehat{U_M}$ is contained in $\widehat P$. Every orbit of $\widehat P$ on the $2s$ blocks has size $s$, and the orbits of $\widehat{R_M}$ and $\widehat{U_M}$ also have size $s$ and are contained in $\widehat P$-orbits; hence all these orbit partitions coincide. Merging the $s$ blocks of $\Delta$ in each $\widehat P$-orbit gives a $Y$-invariant partition with two blocks of size $rs=n$.

We have shown that, when $r<s<2r$, successive conjugations yield a $Y$-invariant partition $\calD=\{B_1,B_2\}$ with both blocks of size $n$. We now subdivide each block of $\calD$ into $r$ blocks of size $s$ so that the resulting partition is invariant under $Y$. The order of the permutation image of the odd-order group $R_M$ on the two blocks divides $|R_M|$ and is therefore odd. It also divides $|\Sym(2)|=2$, so this order is $1$. Thus $R_M$ acts trivially on $\calD$, and each $B_i$ is $R_M$-invariant. Since $R$ is regular, $R_M$ is semiregular of order $n$, and every orbit has length $n$. As $B_i$ has size $n$ and is $R_M$-invariant, it is an $R_M$-orbit. Thus $B_1,B_2$ are the two orbits of $R_M$. For $U_M$, the order of its permutation image divides $|U_M|$ and is therefore odd, and it also divides $2$, so it is $1$. Thus $U_M$ acts trivially on $\calD$, and each $B_i$ is $U_M$-invariant. Since $U$ is regular, $U_M$ is semiregular of order $n$, and every orbit has length $n$. As $B_i$ has size $n$ and is $U_M$-invariant, it is a $U_M$-orbit. Thus $B_1,B_2$ are the two orbits of $U_M$. Since $R_s\leq R_M$ and $U_s\leq U_M$, both $R_s$ and $U_s$ stabilize each $B_i$. Set $F=\fix_Y(\calD)$. Then $R_s,U_s\leq F$. Choose a Sylow $s$-subgroup $P$ of $F$ containing $R_s$. The group $U_s$ is contained in some Sylow $s$-subgroup $Q$ of $F$. By Lemma~\ref{std:sylow}, $Q$ and $P$ are conjugate in $F$, so there exists $f\in F$ such that $Q^f=P$, and then $U_s^f\leq P$. Conjugate $U$ by $f$, retaining the notation $U$. Then $R_s$ and $U_s$ both lie in $P$. The group $P$ is an $s$-group, and $P\leq F$ stabilizes each $B_i$. Thus, on each $B_i$, the lengths of the orbits of $P$ are powers of $s$ and do not exceed $n=rs<s^2$, and every orbit contains an $R_s$-orbit of length $s$. Hence they all have length $s$. Consequently, the orbit partition $\calE$ of $P$ has $r$ blocks in each of the two blocks of $\calD$, giving $2r$ blocks in total, each of size $s$. For $x\in B_i$, we have $x^{R_s}\subseteq x^P$ and $|x^{R_s}|=s=|x^P|$, so $x^{R_s}=x^P$. Thus $\calE$ is the orbit partition of $R_s$. Moreover, $|x^{U_s}|=s$ and $x^{U_s}\subseteq x^P$, so $x^{U_s}=x^P$. Thus $\calE$ is also the orbit partition of $U_s$. By Fact 1, $\calE$ is invariant under $Y$.

Fix $B\in\calE$. By Fact 2, $R_s^B$ and $U_s^B$ are both transitive groups of order $s$ on $B$. Since $B$ is a $P$-orbit, $P$ fixes $B$ setwise; together with $R_s,U_s\leq P$, this gives $R_s^B,U_s^B\leq P^B$. The group $P^B$ is an $s$-subgroup of $\Sym(B)$, so $|P^B|$ is a power of $s$ and, by Lemma~\ref{std:lagrange}, divides $|\Sym(B)|=s!$. Since the prime factor $s$ occurs with multiplicity $1$ in $s!$, the order $|P^B|$ divides $s$. As $|R_s^B|=|U_s^B|=s$, it follows that $R_s^B=P^B=U_s^B$. This common group has prime order $s$. By Lemma~\ref{std:lagrange}, the order of each nonidentity element divides $s$ and is not $1$, and therefore equals $s$. Thus every nonidentity element generates the group, so the group is cyclic. It is transitive on $B$ and has order $|B|$, so Lemma~\ref{std:orbitstab} shows that its point stabilizers are trivial. Hence it is regular on $B$.

Finally, put $\calE_i=\{B\in\calE:B\subseteq B_i\}$ for $i=1,2$. Since both $\calD=\{B_1,B_2\}$ and $\calE$ are invariant under $Y$, every element of $Y$ maps each $B_i$ to some $B_j$ and therefore maps $\calE_i$ to some $\calE_j$. Hence the action of $Y$ on $\calE$ preserves the partition $\{\calE_1,\calE_2\}$, where $\calE_1$ and $\calE_2$ each have $r$ elements. Consequently, $Y^{\calE}$ embeds into $(\Sym(\calE_1)\times\Sym(\calE_2))\rtimes C_2$, so $|Y^{\calE}|$ divides $2(r!)^2$. Since $r$ and $s$ are primes with $s>r$, every prime divisor of $2(r!)^2$ is smaller than $s$; hence $s\nmid|Y^{\calE}|$, which proves Lemma~\ref{lem:blocks}(iii).
Since $s$ is an odd prime, $s=2r$ is impossible. Thus the cases $s>2r$ and $r<s<2r$ cover all possibilities with $r<s$, proving the lemma.
\end{proof}

\begin{lemma}\label{lem:dihedral}
Let $p$ be a prime and let $q$ be an odd prime. Then the following hold.
\begin{enumerate}
\item[(i)] $C_p\times D_{2q}$ is a DCI-group if and only if $p\notin\{2,q\}$.
\item[(ii)] Suppose that $q>2p^2$ and that $A$ is a group of order $p^2$. Then $A\times D_{2q}$ is a DCI-group if and only if $p$ is odd and $A\cong C_p^2$.
\end{enumerate}
\end{lemma}
\begin{proof}[Proof of Lemma~\ref{lem:dihedral}(i)]
For the necessity, if $p=2$, we take for $a$ the nonidentity element of $C_2$, which is central in $C_2\times D_{2q}$, and take for $b$ a reflection of $D_{2q}$. If $p=q$, we take for $a$ a generator of $C_q$, which is central in $C_q\times D_{2q}$, and take for $b$ an element of order $q$ in the rotation subgroup of $D_{2q}$. In either case, $a$ and $b$ have order $p$, while $a$ is central in $X=C_p\times D_{2q}$ and $b$ is not. Each of the Cayley digraphs $\Cay(X,\{a\})$ and $\Cay(X,\{b\})$ is a disjoint union of $|X|/p$ directed cycles of length $p$, so they are isomorphic. However, no automorphism of $X$ maps $a$ to $b$, because every group automorphism preserves the center. Thus $\Cay(X,\{a\})$ is not a CI-subset, and $X$ is not a DCI-group.

Now suppose that $p\notin\{2,q\}$, so that $p$ and $q$ are distinct odd primes. Let $r=\min(p,q)$, $s=\max(p,q)$, and $n=rs$. The proof uses only $r$ and $s$ and does not distinguish between the two possible orderings of $p,q$.

We first describe the structure of $X$. If $s=p$, then $r=q$ and $X=C_s\times D_{2r}$; in this case take $W=D_{2r}$, acting trivially on $C_s$. If $s=q$, then $r=p$ and $X=C_r\times D_{2s}$, where $D_{2s}=\langle u\rangle\langle v\rangle$ with $u$ of order $s$, $v$ of order $2$, and $vuv^{-1}=u^{-1}$; in this case take $W=C_r\times C_2\cong C_{2r}$. In the second case, $W$ acts on $C_s$ through the projection $W\to C_2$: the elements of odd order in $W$ act trivially and the remaining elements act by inversion. In either case, the action is described by a homomorphism $\chi:W\to\{1,-1\}\leq\F_s^\times$, and we may write $X$ as
\begin{equation}\label{eq:law}
X=C_s\rtimes W=\{(x,t): x\in W,\ t\in\F_s\},\qquad
(x,t)(d,u)=(xd,\ t+\chi(x)u).
\end{equation}
The multiplication defined by~\eqref{eq:law} is associative because $\chi$ is a homomorphism: using $\chi(xd)=\chi(x)\chi(d)$, a direct calculation gives $((x,t)(d,u))(e,v)=(xde,\ t+\chi(x)u+\chi(xd)v)=(x,t)((d,u)(e,v))$. The identity is $(1,0)$, and the inverse is $(x,t)^{-1}=(x^{-1},-\chi(x)t)$, where we use $\chi(x)^2=1$.

In both cases, we have
\begin{equation}\label{eq:chi-invariant}
\chi\circ\alpha=\chi\qquad(\alpha\in\Aut(W)).
\end{equation}
If $s=p$, then $\chi\equiv1$, so~\eqref{eq:chi-invariant} holds. If $s=q$, then $W=C_{2r}$, and $\chi$ takes the value $1$ on the unique subgroup of $W$ of order $r$ and the value $-1$ on the remaining elements. Since the subgroup of order $r$ in $W$ is unique, it is characteristic in $W$ and is therefore mapped to itself by every $\alpha\in\Aut(W)$. Every automorphism of $W$ thus preserves the unique index-two subgroup and hence preserves the coset on which $\chi=-1$, so~\eqref{eq:chi-invariant} holds.

Let $\Gamma$ be any Cayley digraph on $X$. If $\Gamma$ is empty or complete, then every Cayley digraph of $X$ isomorphic to it is likewise empty or complete, respectively, and the two connection sets are equal. It therefore suffices to consider the case where $\Gamma$ is neither empty nor complete. By Lemma~\ref{std:babai}, it suffices to prove that any two regular subgroups $R,U$ of $\Aut(\Gamma)$ isomorphic to $X$ are conjugate in $\Aut(\Gamma)$. Fix such $R,U$, and put $U_0=U$. By Lemma~\ref{lem:blocks}, after conjugating $U$ by an element of $\langle R,U\rangle$, we may assume that $R_s$ and $U_s$ have the same orbit partition $\calE$, satisfying (i)--(iii) of that lemma. Put $K=\langle R,U\rangle$ and $\overline K=K^{\calE}$. By Lemma~\ref{lem:blocks}(iii), $s\nmid|\overline K|$. We first choose an origin (that is, the point of coordinate $0$) in each block of the vertex set of $\Gamma$ that is compatible with both $R$ and $U$, and then use these origins to define two systems of group coordinates.

For each $B\in\calE$, identify $B$ with $\F_s$ so that the common group $R_s^B=U_s^B$ becomes the translation group under this identification. Since $R_s^B$ is a cyclic regular group of order $s$ on $B$, choose a generator $z_B$. Choose a point $x_B\in B$ and assign coordinate $0$ to $x_B$. For each $k\in\F_s$, assign to the point $z_B^k(x_B)$ the residue of $k$ modulo $s$, viewed as an element of $\F_s$; since $z_B$ has order $s$ and acts regularly on $B$, this defines a bijection between $B$ and $\F_s$. Under this identification, the permutation induced by $z_B$ is the translation $t\mapsto t+1$. Hence, for every $c\in\F_s$, the corresponding element $z_B^c$ of this group sends the point of $B$ with coordinate $t$ to the point with coordinate $t+c$. Thus this identification has the required property.

For $g\in K$, let $g|_B$ denote the restriction of $g$ to $B$, which is a bijection from $B$ to $g(B)$ and will be called a map between blocks. If $g\in R$, then $R_s\trianglelefteq R$ gives $(g|_B)R_s^B(g|_B)^{-1}=R_s^{g(B)}$. If $g\in U$, then $U_s\trianglelefteq U$ gives $(g|_B)U_s^B(g|_B)^{-1}=U_s^{g(B)}$. Since $R_s^B=U_s^B$ and $R_s^{g(B)}=U_s^{g(B)}$, we also have $(g|_B)R_s^B(g|_B)^{-1}=R_s^{g(B)}$ for $g\in U$. This identity is preserved under products and inverses: if it holds for $g,h$, then $(gh)|_B=g|_{h(B)}h|_B$ gives $((gh)|_B)R_s^B((gh)|_B)^{-1}=g|_{h(B)}\bigl((h|_B)R_s^B(h|_B)^{-1}\bigr)(g|_{h(B)})^{-1}=R_s^{gh(B)}$, so it also holds for $gh$; if it holds for $g$, then $(g^{-1})|_{g(B)}=(g|_B)^{-1}$ shows that it also holds for $g^{-1}$. It also holds for the identity element. Hence the set of elements of $K$ satisfying it is a subgroup of $K$. Every element of $R\cup U$ satisfies it, and $K$ is generated by $R\cup U$. Therefore
\begin{equation}\label{eq:blockconj}
 (g|_B)R_s^B(g|_B)^{-1}=R_s^{g(B)}\qquad (g\in K,\ B\in\calE).
\end{equation}

Using the coordinates on the blocks, we express each map $g|_B:B\to g(B)$ as a bijection of $\F_s$. Equation~\eqref{eq:blockconj} says that this bijection conjugates the translation group on $B$ to the translation group on $g(B)$. Thus, by Lemma~\ref{std:affine}, each map between blocks has a coordinate expression of the form $t\mapsto a_Bt+b_B$, where $a_B\in\F_s^\times$. We call $a_B$ and $b_B$ the slope and constant term of $g|_B$, respectively; both may depend on the source block $B$.

To isolate the elements of $K$ that act by translations on all blocks, let $V$ be the set of all elements of $K$ that fix each $B\in\calE$ setwise and act as translations on the blocks. Thus $g\in V$ if and only if $g|_B(t)=t+c_B(g)$ for every $B\in\calE$. If $g,h\in V$, then $(gh)|_B(t)=t+c_B(g)+c_B(h)$ and $(g^{-1})|_B(t)=t-c_B(g)$, so $gh,g^{-1}\in V$. Hence $V$ is a subgroup of $K$. For $h\in K$, the map $(hgh^{-1})|_{h(B)}=h|_B g|_B(h|_B)^{-1}$ is a translation on $h(B)$, so $hVh^{-1}\leq V$, and thus $V\trianglelefteq K$. Since $R_s$ and $U_s$ both fix every $B\in\calE$ setwise, and $R_s^B=U_s^B$ is the translation group in the chosen coordinates, the definition of $V$ gives $R_s,U_s\leq V$. We record the slopes of each element of $K$ on the blocks together with its permutation of the block set. Since the coordinate expression of each map between blocks is $t\mapsto a_Bt+b_B$ and slopes multiply under composition, this defines a homomorphism from $K$ to $(\F_s^\times)^{2r}\rtimes\overline K$. Its kernel consists of the elements that act trivially on the block set and have slope $1$ on every block, namely $V$. We therefore have an embedding $K/V\hookrightarrow(\F_s^\times)^{2r}\rtimes\overline K$, where $\overline K$ permutes the coordinates. Consequently, $|K/V|$ divides $(s-1)^{2r}|\overline K|$. Since $s\nmid s-1$ and $s\nmid|\overline K|$, we obtain $s\nmid|K/V|$. The group $V$ is a subgroup of the direct product of the additive groups on the blocks, and hence is a normal abelian Hall $s$-subgroup of $K$.

By Lemma~\ref{std:sz}, choose a complement $D$ to $V$ in $K$. Also by Lemma~\ref{std:sz}, every subgroup of $K$ whose order is coprime to $s$ can be conjugated into $D$ by an element of $V$.
To place the $W$-parts of $R$ and $U$ in the same complement $D$, choose group isomorphisms $\iota_R:X\to R$ and $\iota_U:X\to U$. In $X=C_s\rtimes W$, the set $\{(x,0):x\in W\}$ is a subgroup complementary to $C_s$, which we continue to denote by $W$. Its images $R_W=\iota_R(W)$ and $U_W=\iota_U(W)$ under $\iota_R$ and $\iota_U$ are the $W$-parts of $R$ and $U$, respectively.
Since $\iota_R$ is a group isomorphism, $\iota_R(C_s)$ is a subgroup of $R$ of order $s$. This subgroup is unique in $R$, so $\iota_R(C_s)=R_s$. Moreover, $C_s$ is normal in $X=C_s\rtimes W$, so $R_s$ is normal in $R$ and $R=R_sR_W$. For $U$, since $\iota_U$ is a group isomorphism, $\iota_U(C_s)$ is a subgroup of $U$ of order $s$, and hence $\iota_U(C_s)=U_s$. Since $C_s$ is normal, $U_s$ is normal in $U$ and $U=U_sU_W$. Also, $|R_W|=|U_W|=|W|=2r$, and this common order is coprime to $s$. By Lemma~\ref{std:sz}(iii), since $\gcd(|R_W|,|V|)=1$, we may conjugate the complement $D$ by an element of $V$ so that $R_W\leq D$. Applying Lemma~\ref{std:sz}(iii) again to $U_W$, choose $v\in V$ and conjugate $U$ by $v$ so that the resulting $U_W$ also lies in $D$. At the same time, conjugate $\iota_U(g)$ accordingly, replacing $\iota_U(g)$ by $v^{-1}\iota_U(g)v$ and retaining the same notation. Since $U_s\leq V$ and $V$ is abelian, the second conjugation does not change $U_s$, so $\calE$ and the translation groups on the blocks remain unchanged. The groups $R$, $U$ (after the above conjugation), and $D$ all lie in $K\leq\Aut(\Gamma)$.

A choice of one point from each block is called a section. Relative to any fixed section, every other section is uniquely determined by its coordinate increments on the blocks. Thus the set of all sections can be identified with $\prod_{B\in\calE}\F_s$, with affine combinations (that is, linear combinations whose coefficients sum to $1$) of two sections calculated coordinatewise on the blocks. The group $D$ acts on this space of sections by permuting the blocks and applying affine maps between blocks. Since $K=VD$ and $V\cap D=1$, we have $|D|=|K/V|$. As $V$ is a Hall $s$-subgroup of $K$, that is, $s\nmid|K/V|$, we obtain $s\nmid|D|$. Thus $|D|^{-1}$ is defined in $\F_s$. We now choose the origins of the blocks so that they form a section fixed by $D$. Choose any section $\xi$ and average the coordinates given by the elements of $D$ on each block: on each block, sum the coordinates of $g(\xi)$ over $g\in D$ and multiply by $|D|^{-1}$. The coefficients sum to $1$, so the resulting section is independent of the choice of affine origins. Every $h\in D$ preserves affine combinations, and left multiplication by $h$ permutes the summation indices. Hence the resulting section is fixed by $D$. Thus $D$ may permute the blocks, but it sends the chosen origin of each block to the origin of the corresponding image block.

Use the points selected by this section as the new origins of the blocks, and choose one of these origins as a common base point $\omega_0$. Define two maps $\lambda_R,\lambda_U$ by setting $\lambda_R(x,t)=\iota_R(x,t)(\omega_0)$ and $\lambda_U(x,t)=\iota_U(x,t)(\omega_0)$ for $x\in W$ and $t\in\F_s$. Since $R$ and $U$ act regularly on the vertex set, the maps $r\mapsto r(\omega_0)$ from $R$ and $U$ to the vertex set are bijections; since $\iota_R$ and $\iota_U$ are bijections, $\lambda_R$ and $\lambda_U$ are bijections from $X$ to the vertex set of $\Gamma$. By construction they satisfy $\lambda_R X_L\lambda_R^{-1}=R$ and $\lambda_U X_L\lambda_U^{-1}=U$.
The subgroup $C_s=\{(1,t):t\in\F_s\}$ of $X$ has the fibers $\{x\}\times\F_s$ as its orbits under the left regular action (we call a subset of the form $\{x\}\times\F_s$ a fiber of $X$). Since $\iota_R(C_s)=R_s$ and $\iota_U(C_s)=U_s$, and since $\lambda_R$ and $\lambda_U$ conjugate the left regular action to $R$ and $U$, respectively, both maps send each fiber $\{x\}\times\F_s$ onto a block of $\calE$. Moreover, $R_W,U_W\leq D$ and the chosen section is fixed by $D$. The base point $\omega_0$ is an element of this section, and $\iota_R(x,0)\in R_W\leq D$ for every $x\in W$. Therefore $\lambda_R(x,0)=\iota_R(x,0)(\omega_0)$ belongs to the chosen section and lies in the block $\lambda_R(\{x\}\times\F_s)$. Since the section contains exactly one point of each block, this point is the chosen origin of that block. Also $U_W\leq D$, so $\iota_U(x,0)\in U_W\leq D$ for every $x\in W$. Therefore $\lambda_U(x,0)=\iota_U(x,0)(\omega_0)$ belongs to the chosen section and lies in the block $\lambda_U(\{x\}\times\F_s)$; as the section contains exactly one point of each block, $\lambda_U(x,0)$ is the chosen origin of $\lambda_U(\{x\}\times\F_s)$. Since $(x,t)=(1,t)(x,0)$, the second coordinate $t$ is precisely the translation parameter from this origin under the corresponding Sylow $s$-subgroup.

Using $\lambda_R^{-1}$ and $\lambda_U^{-1}$, respectively, to identify the vertex set of $\Gamma$ with $X$, we obtain two digraphs on $X$. Both digraphs are invariant under $X_L$, so they can be written as $\Cay(X,S)$ and $\Cay(X,T)$, respectively. The map $f=\lambda_U^{-1}\lambda_R$ is an isomorphism from $\Cay(X,S)$ to $\Cay(X,T)$ that maps fibers to fibers and sends the origin of each fiber to the origin of its image fiber. On each block, both bijections conjugate the translation group of $\F_s^+$ to the same translation group. The group $\F_s^+$ is cyclic of order $s$, and its automorphisms are uniquely determined by the image of $1$. Thus every automorphism has the form $t\mapsto at$, where $a\in\F_s^\times$. Consequently, the two coordinate systems differ only by a nonzero scalar factor. Since $f$ sends the origin of each fiber to the origin of its image fiber, its constant term on each fiber is $0$. Therefore $f(x,t)=(\sigma(x),\,b_xt)$, where $\sigma(1)=1$, $b_x\in\F_s^\times$, $\sigma$ is a permutation of the fibers, and $b_x$ is the corresponding nonzero scalar factor. The equality $\sigma(1)=1$ follows from the choice of the common base point $\omega_0$.

We express the condition that $f$ is a digraph isomorphism in terms of the connection elements on the fibers. For $d\in W$, put $S_d=\{u\in\F_s:(d,u)\in S\}$ and $T_d=\{u\in\F_s:(d,u)\in T\}$.
For $x,d\in W$ and $u\in\F_s$, consider the points $(x,-\chi(x)u)$ and $(xd,0)$. By~\eqref{eq:law}, together with $(x,t)^{-1}=(x^{-1},-\chi(x)t)$ and $\chi(x)^2=1$, the connection element from the first point to the second is
\[
\begin{aligned}
(x,-\chi(x)u)^{-1}(xd,0)
&=(x^{-1},-\chi(x)(-\chi(x)u))(xd,0)\\
&=(x^{-1},u)(xd,0)=(d,u),
\end{aligned}
\]
so $(x,-\chi(x)u)$ and $(xd,0)$ form an arc of $\Cay(X,S)$ if and only if $(d,u)\in S$.
These two points form an arc of $\Cay(X,S)$ if and only if their images under $f$ form an arc of $\Cay(X,T)$. Their images are $f(x,-\chi(x)u)=(\sigma(x),-b_x\chi(x)u)$ and $f(xd,0)=(\sigma(xd),0)$. Using the inverse formula $(w,s)^{-1}=(w^{-1},-\chi(w)s)$ and $\chi(\sigma(x))\in\{\pm1\}$, the connection element from the first image point to the second is
\[
(\sigma(x),\,-b_x\chi(x)u)^{-1}(\sigma(xd),0)
=\bigl(\sigma(x)^{-1}\sigma(xd),\ \chi(\sigma(x))b_x\chi(x)u\bigr).
\]
Put $a_x=\frac{b_x\chi(x)}{\chi(\sigma(x))}\in\F_s^\times$. Then $u\in S_d$ if and only if $a_xu\in T_{\sigma(x)^{-1}\sigma(xd)}$, or equivalently,
\begin{equation}\label{eq:slices}
T_{\sigma(x)^{-1}\sigma(xd)}=a_xS_d\qquad(x,d\in W).
\end{equation}

The scalar factor $a_x$ in~\eqref{eq:slices} depends on $x$, so $S_d$ and $T_{\sigma(x)^{-1}\sigma(xd)}$ need not be equal. To eliminate this factor, which varies with $x$, from the comparison, let the color set be the set of orbits of $\F_s^\times$ on the ordered pairs of subsets $(A,B)$ with $A,B\subseteq\F_s$, under the action $(A,B)\mapsto(aA,aB)$. For $(x,y,z)\in W^3$, define $c_S(x,y,z)=\{(aS_{x^{-1}y},aS_{x^{-1}z}):a\in\F_s^\times\}$, and define $c_T$ by replacing $S$ with $T$. Both colorings are invariant under left multiplication. For $g\in W$, we have $(gx)^{-1}(gy)=x^{-1}y$, so $c_S(gx,gy,gz)=c_S(x,y,z)$. Also $(gx)^{-1}(gy)=x^{-1}y$ and $(gx)^{-1}(gz)=x^{-1}z$, so $c_T(gx,gy,gz)=c_T(x,y,z)$. By~\eqref{eq:slices}, for every $(x,y,z)$ we have $\bigl(T_{\sigma(x)^{-1}\sigma(y)},\,T_{\sigma(x)^{-1}\sigma(z)}\bigr)=\bigl(a_xS_{x^{-1}y},\,a_xS_{x^{-1}z}\bigr)$, that is, $c_T(\sigma(x),\sigma(y),\sigma(z))=c_S(x,y,z)$. Hence $\sigma$ is a color-preserving isomorphism from $c_S$ to $c_T$. By Lemma~\ref{std:dobson03}, there exists $\alpha\in\Aut(W)$ such that $c_S(x,y,z)=c_T(\alpha(x),\alpha(y),\alpha(z))$ for all $(x,y,z)\in W^3$.

To find a single scalar factor $a$ satisfying $aS_d=T_{\alpha(d)}$ for all $d\in W$, put $A_d=\{a\in\F_s^\times: aS_d=T_{\alpha(d)}\}$ for each $d\in W$. Thus $A_d$ consists of the scalars that map $S_d$ to $T_{\alpha(d)}$. Since $\alpha$ is a group automorphism, $\alpha(1)=1$. At $(x,y,z)=(1,d,d)$, the equality $c_S(1,d,d)=c_T(\alpha(1),\alpha(d),\alpha(d))$ shows that $(S_d,S_d)$ and $(T_{\alpha(d)},T_{\alpha(d)})$ lie in the same orbit. Hence there exists $a\in\F_s^\times$ such that $aS_d=T_{\alpha(d)}$, so $A_d\neq\emptyset$. Put $H_d=\{b\in\F_s^\times:bS_d=S_d\}$. This is the stabilizer of $S_d$ under scalar multiplication, and hence a subgroup of $\F_s^\times$. Choose any $a_d\in A_d$. Since $aS_d=a_dS_d$ if and only if $a_d^{-1}a\in H_d$, we obtain $A_d=a_dH_d$.
At $(x,y,z)=(1,d,e)$, the equality $c_S(1,d,e)=c_T(\alpha(1),\alpha(d),\alpha(e))$ shows that $(S_d,S_e)$ and $(T_{\alpha(d)},T_{\alpha(e)})$ lie in the same orbit. Thus there is a common scalar $a$ satisfying both $aS_d=T_{\alpha(d)}$ and $aS_e=T_{\alpha(e)}$, so $A_d\cap A_e\neq\emptyset$.
By Lemma~\ref{std:ff-mult}, the multiplicative group $\F_s^\times$ of the finite field is cyclic. Each $A_d$ is a coset of the subgroup $H_d$ of $\F_s^\times$, and these cosets intersect pairwise. By Lemma~\ref{std:crt}, any family of pairwise intersecting cosets of subgroups of a finite cyclic group has nonempty common intersection. Choose $a\in\bigcap_{d\in W}A_d$. Then $aS_d=T_{\alpha(d)}$ holds simultaneously for every $d\in W$.

By~\eqref{eq:chi-invariant}, the map $\Phi(x,t)=(\alpha(x),\,at)$ is an automorphism of $X$. Indeed, $\alpha$ and the map $t\mapsto at$ are both bijections, so $\Phi$ is bijective, and $\chi\circ\alpha=\chi$ gives
\[
\begin{aligned}
\Phi\bigl((x,t)(d,u)\bigr)
&=\bigl(\alpha(xd),\,a(t+\chi(x)u)\bigr)\\
&=\bigl(\alpha(x)\alpha(d),\,at+\chi(\alpha(x))au\bigr)\\
&=\Phi(x,t)\Phi(d,u).
\end{aligned}
\]
Moreover, $(d,u)\in S$ if and only if $u\in S_d$, which is equivalent to $au\in aS_d=T_{\alpha(d)}$, and this is equivalent to $(\alpha(d),au)\in T$. Hence $\Phi(S)=T$.
Thus $\Phi$ is both a group automorphism of $X$ and a digraph isomorphism from $\Cay(X,S)$ to $\Cay(X,T)$. By construction, $\lambda_R$ is a digraph isomorphism from $\Cay(X,S)$ to $\Gamma$, and $\lambda_U$ is a digraph isomorphism from $\Cay(X,T)$ to $\Gamma$. Returning to the vertex set of $\Gamma$, put $h=\lambda_U\Phi\lambda_R^{-1}$. Then $h$ is a composition of digraph isomorphisms, so $h\in\Aut(\Gamma)$. Moreover, $\Phi L_g\Phi^{-1}=L_{\Phi(g)}$ for all $g\in X$, so
\[
\begin{aligned}
hRh^{-1}
&=\lambda_U\Phi X_L\Phi^{-1}\lambda_U^{-1}\\
&=\lambda_U X_L\lambda_U^{-1}=U.
\end{aligned}
\]
Since $hRh^{-1}=U$, the right-conjugation convention gives $R^{h^{-1}}=U$. Each conjugation taking $U_0$ to $U$ was also performed by an element of $\Aut(\Gamma)$. Thus $R$ and $U_0$ are conjugate in $\Aut(\Gamma)$. By Lemma~\ref{std:babai}, $\Gamma$ has the CI property. Since $\Gamma$ was arbitrary, $X$ is a DCI-group. This proves (i).
\end{proof}

\begin{proof}[Proof of Lemma~\ref{lem:dihedral}(ii)]
By Lemma~\ref{std:pq-groups}(ii), either $A\cong C_{p^2}$ or $A\cong C_p^2$.
Suppose first that $p=2$. Then $A$ is abelian of order $4$, so $A$ contains a central involution $a$, whereas a reflection $b$ of $D_{2q}$ is a noncentral involution. Both $(a,1)$ and $(1,b)$ have order $2$, so each generates a cyclic subgroup of order $2$, and every nonidentity element of either subgroup has order $2$. Therefore the Cayley digraphs on $A\times D_{2q}$ with connection sets $\{(a,1)\}$ and $\{(1,b)\}$ are both disjoint unions of $|A\times D_{2q}|/2=4q$ directed cycles of length $2$, and hence are isomorphic. However, no group automorphism of $A\times D_{2q}$ maps $(a,1)$ to $(1,b)$: the element $(a,1)$ lies in the center of $A\times D_{2q}$, whereas $(1,b)$ does not, and every group automorphism maps the center onto itself. Hence $A\times D_{2q}$ is not a DCI-group.

Next suppose that $p$ is odd and $A\cong C_{p^2}$. Then $A$ is not a DCI-group by Lemma~\ref{std:muzychuk}. Choose connection sets $S_0,T_0\subseteq A\setminus\{1\}$ such that $\Cay(A,S_0)\cong\Cay(A,T_0)$ but no $\beta\in\Aut(A)$ satisfies $\beta(S_0)=T_0$. Put $S=S_0\times\{1\}$ and $T=T_0\times\{1\}$ in $A\times D_{2q}$. The Cayley digraph $\Cay(A\times D_{2q},S)$ is a disjoint union of $2q$ copies of $\Cay(A,S_0)$, and $\Cay(A\times D_{2q},T)$ is a disjoint union of $2q$ copies of $\Cay(A,T_0)$. An isomorphism from $\Cay(A,S_0)$ to $\Cay(A,T_0)$ therefore induces an isomorphism between these two disjoint unions. Since $q>2p^2$ and $p,q$ are odd primes, we have $q\ne p$ and $\gcd(|A|,|D_{2q}|)=1$. By Lemma~\ref{std:coprime-direct}, every automorphism of $A\times D_{2q}$ has the form $\beta\times\gamma$, where $\beta\in\Aut(A)$ and $\gamma\in\Aut(D_{2q})$. Such an automorphism cannot map $S$ to $T$, because that would give $\beta(S_0)=T_0$. Hence $A\times D_{2q}$ is not a DCI-group.

It remains to consider the case where $p$ is odd and $A\cong C_p^2$. Identify $A$ with the additive group $\F_p^2$. Put $W=C_2\times A$, let $0_W=(0,0)\in W$ be its identity, and put $X=A\times D_{2q}$. In the notation of~\eqref{eq:law} with $s=q$ and $\chi(i,x)=(-1)^i$ for $i\in C_2$ and $x\in A$, we write the elements of $X$ as $(i,x,t)$ with $i\in C_2$, $x\in A$, and $t\in\F_q$. The group operation is $(i,x,t)(\delta,d,u)=\bigl(i+\delta,\ x+d,\ t+(-1)^iu\bigr)$, where $\delta\in C_2$, $d\in A$, and $u\in\F_q$. We call $\{0\}\times A$ and $\{1\}\times A$ the two layers of $W$. We prove that every Cayley digraph on $X$ has the CI property. If $\Gamma$ is empty or complete, then every Cayley digraph on $X$ isomorphic to $\Gamma$ is also empty or complete, respectively, so its connection set is $\emptyset$ or $X\setminus\{1\}$, respectively, which equals the connection set of $\Gamma$; thus $\Gamma$ has the CI property. Hence we may assume that $\Gamma=\Cay(X,S_*)$ is neither empty nor complete. Let $R,U\leq\Aut(\Gamma)$ be regular subgroups isomorphic to $X$, and put $U_0=U$.

Let $K=\langle R,U\rangle$. By Sylow's theorem, choose a Sylow $q$-subgroup $Q$ of $K$ containing $R_q$, and a Sylow $q$-subgroup $Q'$ of $K$ containing $U_q$. Then there exists $a\in K$ such that $(Q')^a=Q$. Conjugate $U_0$ by $a$, write $U_1=U_0^a$, and retain the notation $U$. Then $(U_q)^a\leq Q$, so the new $U_q$ and $R_q$ both lie in $Q$. Every $Q$-orbit contains an $R_q$-orbit of size $q$ and has size at most $|X|=2p^2q<q^2$. Since $Q$ is a $q$-group, all its orbit sizes are powers of $q$, so every $Q$-orbit has size $q$. Since $U_q$ is also semiregular of order $q$, the orbit partition $\calE$ of $Q$ is common to $R_q$ and $U_q$. By normality of $R_q$ and $U_q$ in $R$ and $U$, respectively, $\calE$ is invariant under $K=\langle R,U\rangle$. On each block $B\in\calE$, the induced groups $R_q^B$ and $U_q^B$ both have order $q$ and both lie in the $q$-subgroup $Q^B$ of $\Sym(B)$, whose order divides $q!$. Hence $R_q^B=U_q^B$. Also $q\nmid|K^{\calE}|$, since $|\calE|=2p^2<q$.

Each of $R$ and $U$ acts transitively on $\calE$. For the action of $R$ on $\calE$, the kernel contains $R_q$, and transitivity on $|\calE|=2p^2$ blocks gives $|R^{\calE}|\geq2p^2$. Thus $|\ker(R\to R^{\calE})|\leq q$. Since it contains $R_q$, it equals $R_q$, and $R^{\calE}$ is a regular copy of $W$. For the action of $U$ on $\calE$, the kernel contains $U_q$, and transitivity on $|\calE|=2p^2$ blocks gives $|U^{\calE}|\geq2p^2$. Thus $|\ker(U\to U^{\calE})|\leq q$. Since it contains $U_q$, it equals $U_q$, and $U^{\calE}$ is also a regular copy of $W$.

Let $P_R$ and $P_U$ be the Sylow $p$-subgroups of $R^{\calE}$ and $U^{\calE}$, respectively. Each has order $p^2$ and is normal in the corresponding copy of $W$. Choose a Sylow $p$-subgroup $P$ of $K^{\calE}$ containing $P_R$. By Sylow's theorem in $K^{\calE}$, some conjugate of $P_U$ lies in $P$. Lift this conjugation to an element $k\in K$, conjugate $U$ by $k$, write $U_2=U_1^k$, and retain the notation $U$. The element $k$ preserves $\calE$ and maps the common translation group $R_q^B=U_q^B$ on each block $B$ to the common translation group $R_q^{k(B)}=U_q^{k(B)}$ on the image block. Indeed, this follows from the normality of $R_q$ and $U_q$ in $R$ and $U$ together with the fact that $K$ is generated by $R$ and $U$. Hence after this conjugation we still have $R_q^B=U_q^B$ for every block $B\in\calE$.

Now $P_R$ and $P_U$ have the same two orbits on $\calE$. Indeed, $P_R$ is a semiregular $p$-subgroup of order $p^2$, so every $P$-orbit has size at least $p^2$. Since $P$ is a $p$-group acting on $2p^2$ blocks and $2p^2<p^3$, every $P$-orbit has size $p^2$, and $P$ has exactly two orbits. Each $P_R$-orbit has size $p^2$ and is contained in a $P$-orbit, so $P_R$ and $P$ have the same orbits. Also $P_U$ is a semiregular $p$-subgroup of order $p^2$, so every $P_U$-orbit has size $p^2$ and is contained in a $P$-orbit of size $p^2$. Hence every $P_U$-orbit equals a $P$-orbit, and $P_U$ and $P$ have the same orbits.

Reset $K=\langle R,U\rangle$ after this conjugation. We now construct coordinates on the block system $\calE$. For each $B\in\calE$, the common group $R_q^B=U_q^B$ is cyclic regular of order $q$ on $B$. Choose a generator $z_B$ of $R_q^B=U_q^B$ and a point $x_B\in B$, and identify $z_B^k(x_B)$ with $k\in\F_q$. This gives a bijection between $B$ and $\F_q$ under which $R_q^B=U_q^B$ corresponds to the translation group. For $g\in K$, since $R_q\trianglelefteq R$ and $U_q\trianglelefteq U$, and $R_q^{B'}=U_q^{B'}$ for every block $B'$, while $K$ is generated by $R$ and $U$, the restriction $g|_B$ conjugates the translation group on $B$ to the translation group on $g(B)$. Hence, by Lemma~\ref{std:affine}, in these coordinates $g|_B(t)=a_B(g)t+b_B(g)$, where $a_B(g)\in\F_q^\times$. Let $V$ be the subgroup of $K$ consisting of the elements that fix every $B\in\calE$ and act as translations on each block, that is, $g\in V$ if and only if $g(B)=B$ and $g|_B(t)=t+c_B(g)$ for all $B\in\calE$. Then $V$ is a subgroup of $K$ and $R_q,U_q\leq V$. Mapping $g\in K$ to its block slopes $(a_B(g))_{B\in\calE}$ and its permutation $g^{\calE}$ on $\calE$ defines a homomorphism from $K$ into $(\F_q^\times)^{2p^2}\rtimes K^{\calE}$ whose kernel is exactly $V$. Hence $|K/V|$ divides $(q-1)^{2p^2}|K^{\calE}|$. Since $q>2p^2$, we have $q\nmid(q-1)$, and we also have $q\nmid|K^{\calE}|$, so $q\nmid|K/V|$. The group $V$ embeds into the direct product $\F_q^{2p^2}$ of the additive groups of the blocks, so $V$ is a normal abelian Hall $q$-subgroup of $K$. By Lemma~\ref{std:sz}, choose a complement $D$ to $V$ in $K$; every subgroup of $K$ whose order is coprime to $q$ can be conjugated into $D$ by an element of $V$. Choose group isomorphisms $\iota_R:X\to R$ and $\iota_U:X\to U$. In $X=C_q\rtimes W$, the subgroup $W$ is complementary to $C_q$; put $R_W=\iota_R(W)$ and $U_W=\iota_U(W)$. The number of Sylow $q$-subgroups of $X$ divides $|X|/q=2p^2$ and is congruent to $1\pmod q$; since $2p^2<q$, the Sylow $q$-subgroup of $X$ is unique, and hence $\iota_R(C_q)=R_q$ and $\iota_U(C_q)=U_q$. Also $|R_W|=|U_W|=|W|=2p^2$ is coprime to $q$. By Lemma~\ref{std:sz}(iii), there exists $w\in V$ such that $(R_W)^w\leq D$. Replace $D$ by $D^{w^{-1}}$; this is again a complement to $V$ in $K$, and $R_W\leq D^{w^{-1}}$. Retain the notation $D$ for this new complement. Applying Lemma~\ref{std:sz}(iii) to $U_W$, choose $v\in V$ such that $(U_W)^v\leq D$. Conjugate $U_2$ by $v$, write $U_3=U_2^v=U_0^{akv}$, retain the notation $U$, and replace $\iota_U$ by $\iota_U^v(g)=v^{-1}\iota_U(g)v$, still denoted by $\iota_U$. The new subgroup $U_W=\iota_U(W)$ is then $(U_W)^v$, which lies in $D$. Since $U_q\leq V$ and $V$ is abelian, this conjugation fixes $U_q$ pointwise. Moreover, $V$ stabilizes every block of $\calE$ setwise and acts by translations on each block, so $\calE$ and the two orbits of $P$ remain unchanged. Below we continue to use the coordinate system already chosen on each block.

A choice of one point from each block is called a section. Relative to any fixed section, every other section is uniquely determined by its coordinate increments on the blocks, so the set of all sections can be identified with $\prod_{B\in\calE}\F_q$, with affine combinations (that is, linear combinations whose coefficients sum to $1$) calculated coordinatewise on the blocks. The group $D$ acts on this space of sections by permuting the blocks and applying affine maps between blocks. Since $|D|=|K/V|$ and $q\nmid|K/V|$, we have $q\nmid|D|$, so $|D|^{-1}$ is defined in $\F_q$. Choose any section $\xi$, sum on each block the coordinates of $g(\xi)$ over $g\in D$, and multiply by $|D|^{-1}$. The resulting section is independent of the choice of affine origins and is fixed by $D$. Take the origins of the blocks from this $D$-fixed section and choose one of these origins as the common base point $\omega_0$. For $x\in W$ and $t\in\F_q$, define $\lambda_R(x,t)=\iota_R(x,t)(\omega_0)$ and $\lambda_U(x,t)=\iota_U(x,t)(\omega_0)$. Since $R$ and $U$ act regularly on the vertex set, $\lambda_R$ and $\lambda_U$ are bijections from $X$ to the vertex set of $\Gamma$, and both map the left regular orbits of $C_q$, namely the fibers $\{x\}\times\F_q$ (we call a subset of the form $\{x\}\times\F_q$ a fiber of $X$), onto the blocks of $\calE$. Since $R_W,U_W\leq D$ and the chosen section is fixed by $D$, the points $\lambda_R(x,0)$ and $\lambda_U(x,0)$ are the origins given by this section in their respective image blocks. Using $\lambda_R^{-1}$ and $\lambda_U^{-1}$ to identify the vertex set with $X$, we obtain the digraphs $\Cay(X,S)$ and $\Cay(X,T)$. The map $f=\lambda_U^{-1}\lambda_R$ maps fibers to fibers, maps the origin of each fiber to the origin of its image fiber, and sends the translation action of $\F_q^+$ on each block to the same translation group in both coordinate systems. Every automorphism of $\F_q^+$ is determined by the image of $1$ and hence has the form $t\mapsto at$ with $a\in\F_q^\times$. Also $\lambda_R(0_W,0)=\omega_0=\lambda_U(0_W,0)$, so the induced permutation $\sigma$ of $W$ satisfies $\sigma(0_W)=0_W$. Therefore $f(x,t)=(\sigma(x),b_xt)$, where $\sigma$ is a permutation of $W$ and $b_x\in\F_q^\times$. The two aligned Sylow $p$-subgroups have the same two orbits on the block set, namely the orbits corresponding to the layers $\{0\}\times A$ and $\{1\}\times A$. Since the common base point lies in layer $0$ in both coordinate systems, $f$ preserves each layer. Hence there are bijections $f_i:A\to A$ and scalars $b_{i,x}\in\F_q^\times$ such that $f(i,x,t)=\bigl(i,f_i(x),b_{i,x}t\bigr)$, where the first coordinate belongs to $C_2$, and $f_0(0)=0$.

Let $L$ be the regular translation group of $A$ on the layer $\{0\}\times A$. In the $U$-coordinates, the images of the two aligned Sylow $p$-subgroups on this layer are $f_0Lf_0^{-1}$ and $L$. Both are induced by subgroups of the $p$-group $P$ acting on this layer, so the group $J=\langle L,f_0Lf_0^{-1}\rangle$ is a $p$-group. For $\delta\in C_2$ and $d\in A$, put $S_{\delta,d}=\{u\in\F_q:(\delta,d,u)\in S\}$ and $T_{\delta,d}=\{u\in\F_q:(\delta,d,u)\in T\}$; we call them slices of $S$ and $T$, respectively. Write $b_x=b_{0,x}$ for $x\in A$, and write $b_0=b_{0,0}$. Since $f$ preserves layers, we have $\chi(\sigma(i,x))=\chi(i,f_i(x))=(-1)^i=\chi(i,x)$. Hence the scalar $a_x$ in~\eqref{eq:slices} equals $b_{i,x}$, and~\eqref{eq:slices} gives
\begin{equation}\label{eq:4a}
T_{\delta,\,f_{i+\delta}(x+d)-f_i(x)}=b_{i,x}S_{\delta,d}
\qquad(i,\delta\in C_2,\ x,d\in A).
\end{equation}

Call $S_{\delta,d}$ proper if it is nonempty and different from $\F_q$. We claim that if $S_{\delta,d}$ is proper, then
\begin{equation}\label{eq:4b}
b_{i+\delta,x+d}=b_{i,x}\qquad(i,\delta\in C_2,\ x,d\in A).
\end{equation}
Indeed, fix $u\in S_{\delta,d}$. For every $t\in\F_q$, the points $(i,x,t)$ and $(i+\delta,x+d,t+(-1)^iu)$ are joined by the connection element $(\delta,d,u)$. Their images under $f$ are $(i,f_i(x),b_{i,x}t)$ and $(i+\delta,f_{i+\delta}(x+d),b_{i+\delta,x+d}(t+(-1)^iu))$. The connection element from the first image point to the second has third coordinate $b_{i+\delta,x+d}u+(-1)^i(b_{i+\delta,x+d}-b_{i,x})t$. Since this element belongs to $T$ for every $t\in\F_q$, the slice $T_{\delta,f_{i+\delta}(x+d)-f_i(x)}$ contains $b_{i+\delta,x+d}u+(-1)^i(b_{i+\delta,x+d}-b_{i,x})\F_q$. If $b_{i+\delta,x+d}\ne b_{i,x}$, this set is all of $\F_q$, contradicting~\eqref{eq:4a}, because $b_{i,x}S_{\delta,d}$ is proper. Thus $b_{i+\delta,x+d}=b_{i,x}$, proving~\eqref{eq:4b}.

If $S_{\delta,d}$ is proper, then applying~\eqref{eq:4b} $p+1$ times and using $(p+1)(\delta,d)=(0,d)$ in $C_2\times A$ gives $b_{i,x+d}=b_{i,x}$ for all $i\in C_2$ and $x\in A$, in particular $b_{x+d}=b_x$. If some $S_{1,d}$ is proper, then applying~\eqref{eq:4b} $p$ times and using $p(1,d)=(1,0)$ gives $b_{1,x}=b_{0,x}=b_x$ for all $x\in A$.

Now fix a subset $C\subseteq\F_q$ and define two matrices over $\F_2$, indexed by $A$, by
\[
M_C(x,y)=\mathbf 1_{\{b_xS_{1,y-x}=C\}},\qquad
N_C(x,y)=\mathbf 1_{\{T_{1,y-x}=C\}}\qquad(x,y\in A).
\]
Let $F_i$ be the permutation matrix of $f_i$, so $F_ie_x=e_{f_i(x)}$, where $\{e_x:x\in A\}$ is the standard basis of $\F_2^A$. If some $S_{1,d}$ is proper, then $b_{1,x}=b_x$ for all $x$, and the identities below follow from~\eqref{eq:4a} with $\delta=1$ and $i=0,1$. If no $S_{1,d}$ is proper, then each $S_{1,d}$ is empty or all of $\F_q$, so multiplication by any nonzero scalar leaves $S_{1,d}$ unchanged, and the identities below also follow from~\eqref{eq:4a}. Thus $F_0M_CF_1^{-1}=N_C=F_1M_CF_0^{-1}$. Multiplying the two identities gives
\begin{equation}\label{eq:matrix-square}
F_0M_C^2F_0^{-1}=N_C^2.
\end{equation}

Choose $k\ge1$ such that $2^k\equiv1\pmod p$. We claim that $M_C^{2^k}=M_C$ and $N_C^{2^k}=N_C$. For $N_C$, put $P_d(x,y)=\mathbf 1_{\{y=x+d\}}$. Then $N_C=\sum_{d\in A}c_dP_d$ over $\F_2$, where $c_d=\mathbf 1_{\{T_{1,d}=C\}}$. The matrices $P_d$ commute and satisfy $P_d^p=I$. In characteristic two, the $2^k$-th power of a sum of commuting matrices is the sum of their $2^k$-th powers. Since $2^k\equiv1\pmod p$, we have $P_d^{2^k}=P_d$, and hence $N_C^{2^k}=N_C$.

If $C$ is empty or all of $\F_q$, then $M_C(x,y)=\mathbf 1_{\{S_{1,y-x}=C\}}$ depends only on $y-x$. Hence $M_C$ is a sum of the commuting matrices $P_d$ with $P_d^p=I$. In characteristic $2$, the $2^k$-th power of a sum of pairwise commuting matrices equals the sum of their $2^k$-th powers, and $2^k\equiv1\pmod p$ gives $P_d^{2^k}=P_d$. Therefore $M_C^{2^k}=M_C$.
Now suppose that $C$ is neither empty nor all of $\F_q$. Write $M_C=\sum_{d\in A}D_dP_d$, where $D_d$ is the diagonal matrix with $D_d(x,x)=\mathbf 1_{\{b_xS_{1,d}=C\}}$. If $D_d\ne0$, then $S_{1,d}$ is proper and $b_{x+d}=b_x$ for all $x\in A$. Hence $P_d$ commutes with every $D_e$, where $e\in A$. In particular, $P_dD_d=D_dP_d$, and the nonzero summands $D_dP_d$ commute pairwise. For every nonzero $D_d$, we have $D_d^2=D_d$ and $P_d^p=I$. Since $2^k\equiv1\pmod p$, it follows that $(D_dP_d)^{2^k}=D_d^{2^k}P_d^{2^k}=D_dP_d$. Because the nonzero summands commute and the ground field has characteristic two, we conclude that $M_C^{2^k}=M_C$.

Raising~\eqref{eq:matrix-square} to the $2^{k-1}$-th power and using $M_C^{2^k}=M_C$ and $N_C^{2^k}=N_C$ gives $F_0M_CF_0^{-1}=N_C$. As $C$ varies, for $x,d\in A$ the entry of $N_C$ at $(f_0(x),f_0(x+d))$ equals the entry of $F_0M_CF_0^{-1}$ at the same row and column. Hence $T_{1,f_0(x+d)-f_0(x)}=b_xS_{1,d}$. For $\delta=0$, equation~\eqref{eq:4a} with $i=0$ already gives $T_{0,f_0(x+d)-f_0(x)}=b_xS_{0,d}$. Thus, for both $\delta\in C_2$ and all $x,d\in A$,
\begin{equation}\label{eq:4c}
T_{\delta,\,f_0(x+d)-f_0(x)}=b_xS_{\delta,d}.
\end{equation}

We next replace $f_0$ by a linear map.
Since $J$ is a nontrivial finite $p$-group, choose $z\in Z(J)$ of order $p$. A regular abelian permutation group is its own centralizer in $\Sym(A)$, so $z\in L$ and $z\in f_0Lf_0^{-1}$, because $z$ centralizes both $L$ and $f_0Lf_0^{-1}$. Choose bases of the source and target copies of $A$ so that $f_0^{-1}zf_0$ and $z$ both act as $(u,v)\mapsto(u,v+1)$.

On the $p$ orbits of $z$, the group $J$ induces a $p$-subgroup of $\Sym(p)$. Since $L$ and $f_0Lf_0^{-1}$ each induce the regular translation group on the set of these orbits, this induced $p$-subgroup is just the translation group. Thus $f_0$ induces a bijection of the orbit set that normalizes the translation group. This bijection fixes $0$, so by Lemma~\ref{std:affine} it is multiplication by a nonzero scalar. After rescaling the first target coordinate, $f_0$ preserves the first coordinate. Since $f_0$ intertwines the two translations $v\mapsto v+1$, there is a function $g:\F_p\to\F_p$ with $g(0)=0$ such that $f_0(u,v)=(u,v+g(u))$ for all $u,v\in\F_p$. If $g$ is linear over $\F_p$, take $\beta=f_0$. Setting $x=0$ in~\eqref{eq:4c} gives $T_{\delta,\beta(d)}=b_0S_{\delta,d}$ for all $\delta\in C_2$ and $d\in A$.

Suppose now that $g$ is not linear. Then for every $a\ne0$ the difference $\Delta_ag(u)=g(u+a)-g(u)$ is nonconstant. Indeed, if it were constant, then $g(0)=0$ would give $g(a)=\Delta_ag(0)$, and iteration along $\langle a\rangle=\F_p$ would give $g(na)=ng(a)$ for every $n\in\F_p$, so $g$ would be linear. Fix $\delta\in C_2$, $a\in\F_p^\times$, and $c\in\F_p$, and put $d=(a,c)$. Taking $x=md$ with $m\in\F_p$ in~\eqref{eq:4c}, and noting that $b_{md}=b_0$ when $S_{\delta,d}$ is proper while multiplication by $b_{md}$ leaves $S_{\delta,d}$ unchanged otherwise, we obtain $T_{\delta,(a,c+\Delta_ag(u))}=b_0S_{\delta,(a,c)}$ for $u,c\in\F_p$, where $u=ma$.

Since $\Delta_ag$ is nonconstant, choose $u_1,u_2\in\F_p$ with $\Delta_ag(u_1)\ne\Delta_ag(u_2)$. For every $c\in\F_p$, the displayed identity gives $T_{\delta,(a,c+\Delta_ag(u_1))}=T_{\delta,(a,c+\Delta_ag(u_2))}$. Hence the function $c\mapsto T_{\delta,(a,c)}$ has the nonzero additive period $\Delta_ag(u_1)-\Delta_ag(u_2)$ and is therefore constant, since this period generates the additive group $\F_p$.

Let $\beta:A\to A$ be the linear map defined by $\beta(1,0)=(1,g(1))$ and $\beta(0,1)=(0,1)$. For $d=(a,c)$ with $a\ne0$, we have $\beta(d)=(a,c+ag(1))$. The constancy of $c\mapsto T_{\delta,(a,c)}$ together with the displayed identity gives $T_{\delta,\beta(d)}=b_0S_{\delta,d}$. For $d=(0,c)$, we have $\beta(d)=d$ and $f_0(d)=(0,c+g(0))=d$. In~\eqref{eq:4c} take $x=0$; since $f_0(0)=0$, we obtain $T_{\delta,\beta(d)}=T_{\delta,f_0(d)-f_0(0)}=T_{\delta,d}=b_0S_{\delta,d}$. Thus in the nonlinear case we still have $T_{\delta,\beta(d)}=b_0S_{\delta,d}$ for every $d\in A$.

In both cases we have a linear map $\beta:A\to A$ and a scalar $b_0\in\F_q^\times$ such that $T_{\delta,\beta(d)}=b_0S_{\delta,d}$ for all $\delta\in C_2$ and $d\in A$. Therefore the map $\Phi:X\to X$ defined by $\Phi(i,x,t)=(i,\beta(x),b_0t)$ is a group automorphism of $X$ and satisfies $\Phi(S)=T$. Indeed, $\beta$ is a linear automorphism of $A$, $t\mapsto b_0t$ is an automorphism of $\F_q^+$, and $\beta$ preserves $\chi(i,x)=(-1)^i$.

Put $h=\lambda_U\Phi\lambda_R^{-1}$. Since $\lambda_R$ is an isomorphism from $\Cay(X,S)$ to $\Gamma$, $\Phi$ induces a digraph isomorphism from $\Cay(X,S)$ to $\Cay(X,T)$, and $\lambda_U$ is an isomorphism from $\Cay(X,T)$ to $\Gamma$, we have $h\in\Aut(\Gamma)$. Moreover, $\lambda_R X_L\lambda_R^{-1}=R$, $\lambda_U X_L\lambda_U^{-1}=U$, and the group automorphism $\Phi$ satisfies $\Phi X_L\Phi^{-1}=X_L$. Hence
\[
hRh^{-1}=\lambda_U\Phi\lambda_R^{-1}R\lambda_R\Phi^{-1}\lambda_U^{-1}
=\lambda_U\Phi X_L\Phi^{-1}\lambda_U^{-1}
=\lambda_U X_L\lambda_U^{-1}=U.
\]
Since $U=U_0^{akv}$ and $a,k,v\in K_0=\langle R,U_0\rangle\leq\Aut(\Gamma)$, put $g=akv$. Then $U=g^{-1}U_0g$. Together with $hRh^{-1}=U$, this gives $(gh)R(gh)^{-1}=U_0$, so $R$ and $U_0$ are conjugate in $\Aut(\Gamma)$. By Lemma~\ref{std:babai}, $\Gamma$ has the CI property. Since $\Gamma$ was arbitrary, $X$ is a DCI-group. This completes the proof of (ii).
\end{proof}

We now prove Theorem~\ref{th:main}.

\begin{proof}[Proof of Theorem~\ref{th:main}]
Let $G$ and $H$ satisfy the hypotheses of Theorem~\ref{th:main}. If one of them is trivial, then $G\times H$ is isomorphic to the other group. An isomorphism of groups maps connection sets bijectively and conjugates automorphism groups, so it preserves the DCI property. Hence two isomorphic finite groups are either both DCI-groups or neither is. Therefore $G\times H$ is a DCI-group in this case. It therefore suffices to consider the case where both $G$ and $H$ are nontrivial. Each of $|G|$ and $|H|$ contributes at least one prime factor, and together they contribute at most three. If neither group has prime order, then each order has at least two prime factors, giving at least four in total, a contradiction. Hence one group has prime order. Interchanging the two groups gives isomorphic direct products, so we may take $G=C_p$, where $p$ is a prime, and put $H=L$. Then $L$ is a DCI-group, $p\nmid|L|$, and $\Omega(|L|)\leq2$. Thus $|L|$ is either a prime $q$, the square $q^2$ of a prime, or a product $qr$ of two primes with $q<r$.

If $|L|=q$, then $C_p\times L\cong C_{pq}$. Since $p\nmid|L|$ and $|L|=q$, we have $p\ne q$, so $pq$ is square-free. The group $C_{pq}$ is cyclic and is therefore a DCI-group by Lemma~\ref{std:muzychuk}.

Suppose next that $|L|=qr$. If $L$ is abelian, Lemma~\ref{std:pq-groups}(i) gives $L\cong C_{qr}$. Since $p\nmid|L|=qr$, the primes $p,q,r$ are pairwise distinct and $pqr$ is square-free. Thus $C_p\times L\cong C_{pqr}$ is cyclic and is a DCI-group by Lemma~\ref{std:muzychuk}. Now suppose that $L$ is nonabelian. If $qr$ were odd, then Lemma~\ref{std:odd-dci} would imply that $L$ is abelian, contrary to the assumption that $L$ is nonabelian. Hence $qr$ is even. Since $q<r$, we have $q=2$, and Lemma~\ref{lem:qr} gives $L\cong C_r\rtimes C_2$. The only element of order $2$ in $(\Z/r\Z)^\times$ is $-1$, so the action is by inversion and $L\cong D_{2r}$. Moreover, $p\nmid|L|=2r$, so $p\notin\{2,r\}$. Thus $p$ and $r$ are distinct odd primes, and Lemma~\ref{lem:dihedral}(i) implies that $C_p\times L=C_p\times D_{2r}$ is a DCI-group.

It remains to consider the case $|L|=q^2$. By Lemma~\ref{std:pq-groups}(ii), $L\cong C_{q^2}$ or $L\cong C_q^2$. If $L$ is noncyclic, then $L\cong C_q^2$ and $C_p\times L\cong C_q^2\times C_p$, which is a DCI-group by Lemma~\ref{std:km}. If $L$ is cyclic, then $L\cong C_{q^2}$. Since $L$ is a DCI-group, Lemma~\ref{std:muzychuk} gives $0\leq e\leq2$ and a square-free odd integer $u$ such that $q^2=2^eu$. If $q$ were an odd prime, then $q^2$ is odd, so $e=0$ and $u=q^2$, which is not square-free, a contradiction. Hence $q=2$ and $L\cong C_4$. In this case, $p\nmid|L|=4$ implies that $p$ is an odd prime and hence square-free. Also, $C_p\times L\cong C_{4p}$, and $4p=2^2\cdot p$ satisfies the conditions of Lemma~\ref{std:muzychuk} with $e=2$ and the odd part $p$. Thus $C_{4p}$ is a DCI-group.

In every case, $C_p\times L$ is a DCI-group, and hence so is $G\times H$.
\end{proof}

We next prove Theorem~\ref{th:sharp}.

\begin{proof}[Proof of Theorem~\ref{th:sharp}]
For a nonnegative integer $k$, let $\mathcal P(k)$ be the statement that for any two finite DCI-groups $G$ and $H$ of coprime orders satisfying $\Omega(|G|)+\Omega(|H|)\le k$, the direct product $G\times H$ is a DCI-group.

Suppose first that $0\le k\le3$. Then $\mathcal P(k)$ follows directly from Theorem~\ref{th:main}, which establishes the case $k=3$.

It remains to show that $\mathcal P(k)$ fails for every $k\ge4$. We first present a fact.

Fact. For every prime $q\ge5$, both $A_4$ and $C_q$ are DCI-groups, $\gcd(12,q)=1$, and $A_4\times C_q$ is not a DCI-group.

\begin{proof}[Proof of the fact]
\renewcommand{\qedsymbol}{}
By Lemma~\ref{std:cprime}, the cyclic group $C_q$ of prime order is a DCI-group. By Lemma~\ref{std:a4}, so is $A_4$. Since $q\ge5$ is prime, $q\nmid12$. To show that $X=A_4\times C_q$ is not a DCI-group, we construct two connection sets $S_1$ and $S_{-1}$ on $X$. We first show that $\Cay(X,S_1)\cong\Cay(X,S_{-1})$ and then that no $\alpha\in\Aut(X)$ satisfies $\alpha(S_1)=S_{-1}$.

For the calculation, take the field $\F_4=\{0,1,\theta,\theta^2\}$, where $\theta^2+\theta+1=0$, and consider the one-dimensional affine group $\operatorname{AGL}(1,4)=\{u\mapsto v+\theta^ju:v\in\F_4,\ j\in\Z/3\Z\}$. The additive group of the field acts on its four elements by translations. Each nonidentity translation is a product of two disjoint transpositions, and multiplication by $\theta$ fixes $0$ and permutes the three nonzero elements cyclically. Thus all twelve affine maps are even permutations. Since there are $4\cdot3=12$ such maps and $A_4$ has twelve elements, these maps constitute all even permutations on four points, so $\operatorname{AGL}(1,4)\cong A_4$. We identify $A_4$ with $\operatorname{AGL}(1,4)$ and write the elements of $X$ as $(v,j,z)$, with $v\in\F_4$, $j\in\Z/3\Z$, and $z\in\Z/q\Z$. The product and inverse are given by
\[
 (v,j,z)(w,i,t)=(v+\theta^jw,j+i,z+t),\qquad
 (v,j,z)^{-1}=(-\theta^{-j}v,-j,-z).
\]
For $\varepsilon\in\{1,-1\}$, put
\[
 S_\varepsilon=\{(1,0,0),(\theta,0,1)\}
      \ \cup\ \{(w,\varepsilon,1):w\in\F_4\}.
\]
Each $S_\varepsilon$ has six elements. Here $(1,0,0)$ denotes a nonidentity translation, and the identity of $X$ is $(0,0,0)$.

Define $f(v,j,z)=(\theta^jv,-j,z)$. Since $\theta^{-j}\theta^j=1$, we have $f^2(v,j,z)=f(\theta^jv,-j,z)=(\theta^{-j}\theta^jv,j,z)=(v,j,z)$. Thus $f^2$ is the identity and $f$ is a bijection. Take $x=(v,j,z)$ and $d=(w,i,t)$. The multiplication rule gives
\[
 f(x)^{-1}=(-\theta^{2j}v,j,-z),\qquad
 f(xd)=\bigl(\theta^{j+i}(v+\theta^jw),-j-i,z+t\bigr).
\]
The coefficient of $w$ in the product is $\theta^j\theta^{j+i}\theta^j=\theta^{3j+i}=\theta^i$. Hence
\begin{equation}\label{eq:increment}
 f(x)^{-1}f(xd)=
 \bigl(\theta^{2j}(\theta^i-1)v+\theta^i w,\,-i,\,t\bigr).
\end{equation}
For $i=0$, the right-hand side equals $(w,0,t)$, so $f$ maps each arc whose connection element is one of the first two elements of $S_1$ to an arc with the same connection element. For $i=t=1$ and a fixed $x$, the first coordinate of the image runs through $\F_4$ as an affine function of $w$ with nonzero slope. The other two coordinates are $(-1,1)$. Thus $f$ maps the six arcs from $x$ with connection elements in $S_1$ bijectively onto the six arcs from $f(x)$ with connection elements in $S_{-1}$. It follows that $f$ is an isomorphism from $\Cay(X,S_1)$ to $\Cay(X,S_{-1})$, so $\Cay(X,S_1)\cong\Cay(X,S_{-1})$.

Suppose that $\alpha\in\Aut(X)$ satisfies $\alpha(S_1)=S_{-1}$. By Lemma~\ref{std:coprime-direct}, we may write $\alpha=\beta\times\gamma$, where $\beta\in\Aut(A_4)$ and $\gamma\in\Aut(C_q)$. Both connection sets project onto $\{0,1\}$ in $C_q$. Since $\alpha(S_1)=S_{-1}$, $\gamma$ maps $\{0,1\}$ onto itself. As $\gamma(0)=0$, we have $\gamma(1)=1$. Since $1$ generates $C_q$, $\gamma$ is the identity automorphism. In each of $S_1$ and $S_{-1}$, the only element with the last coordinate $0$ is $(1,0,0)$. Hence $\alpha(1,0,0)=(1,0,0)$, that is, $\beta(1,0)=(1,0)$.

The element $(\theta,0)$ has order $2$ in $A_4$. For $j=\pm1$, we have
$(w,j)^3=((1+\theta^j+\theta^{2j})w,0)=(0,0)$, and $j\ne0$, so $(w,j)$ has order exactly $3$. In $S_\varepsilon$, the elements $(1,0,0)$ and $(\theta,0,1)$ have orders $2$ and $\operatorname{lcm}(2,q)=2q$, respectively. Each of the remaining four elements is of the form $(w,\varepsilon,1)$. Its projection $(w,\varepsilon)$ onto $A_4$ has order $3$, and its projection onto $C_q$ has order $q$, so the element has order $3q$. Thus each connection set contains one element of order $2$, one of order $2q$, and four of order $3q$. The unique element of order $2q$ in each set is $(\theta,0,1)$, so $\beta(\theta,0)=(\theta,0)$. The translation subgroup $V=\{(w,0):w\in\F_4\}$ is a Sylow $2$-subgroup of $A_4$. Since $V$ is normal in $A_4$, it is the unique Sylow $2$-subgroup. Hence $\beta(V)=V$ and $\beta|_V$ is an $\F_2$-linear automorphism. The elements $(1,0)$ and $(\theta,0)$ form an $\F_2$-basis of $V$, and $\beta$ fixes both of them. It therefore fixes $V$ pointwise.

Consider the element $(0,1,1)$ of order $3q$ in $S_1$. Since automorphisms preserve element orders and the elements of order $3q$ in $S_{-1}$ are precisely $(a,-1,1)$ with $a\in\F_4$, its image must be $(a,-1,1)$ for some $a\in\F_4$, so $\beta(0,1)=(a,-1)$. For every $w\in\F_4$, we have $(a,j)(w,0)(a,j)^{-1}=(\theta^j w,0)$.
Apply $\beta$ to both sides of $(0,1)(1,0)(0,1)^{-1}=(\theta,0)$. It fixes the right-hand side and sends the left-hand side to $(a,-1)(1,0)(a,-1)^{-1}=(\theta^{-1},0)$. Thus $\theta^{-1}=\theta$, which contradicts $\theta^{-1}=\theta^2\ne\theta$ because $\theta$ has order $3$. Thus $S_1$ and $S_{-1}$ lie in distinct orbits under $\Aut(X)$, and $X$ is not a DCI-group. This proves the fact.
\end{proof}

Now fix a prime $q\ge5$ and take $G=A_4$ and $H=C_q$. By the fact proved above, both $G$ and $H$ are DCI-groups and $\gcd(|G|,|H|)=\gcd(12,q)=1$, while $G\times H$ is not a DCI-group. Since $|G|=2^2\cdot3$ and $|H|=q$, we have $\Omega(|G|)=3$ and $\Omega(|H|)=1$, giving $\Omega(|G|)+\Omega(|H|)=4$. Hence $G$ and $H$ satisfy the numerical hypothesis of $\mathcal P(4)$, so $\mathcal P(4)$ fails. For every $k\ge4$ the same pair satisfies $\Omega(|G|)+\Omega(|H|)=4\le k$, so $\mathcal P(k)$ fails as well. It follows that $\mathcal P(k)$ holds exactly when $0\le k\le3$. Thus $3$ is the best possible upper bound on the total number of prime factors.
\end{proof}

\enlargethispage{\baselineskip}
\section{Conclusion}\label{sec:concl}

We have studied direct products of finite DCI-groups of coprime orders. Kov\'acs and Muzychuk conjectured that the direct product of two finite DCI-groups of coprime orders is again a DCI-group, and $A_4\times C_5$ shows that the conjecture fails in general. Theorem~\ref{th:main} gives a sufficient condition under which the conjecture holds. Theorem~\ref{th:sharp} further shows that the bound $3$ in Theorem~\ref{th:main} is optimal.

\section*{Statements and Declarations}

\subsection*{Funding}
Supported by the National Natural Science Foundation of China (Nos. 12261071, 12571019) and the Natural Science Foundation of Qinghai Province (No. \mbox{2025-ZJ-902T}).

\subsection*{Competing interests}
The authors declare that they have no conflicts of interest.

\end{document}